\documentclass[11pt]{amsart}

\usepackage{upgreek}
\usepackage{ytableau}

\usepackage{amsmath, amsxtra, amsthm, amsfonts,amssymb,mathtools,bm}
\usepackage{mathrsfs}
\usepackage[normalem]{ulem}
\usepackage[mathscr]{euscript}
\usepackage{graphicx}
\usepackage{url}
\usepackage{color}
\usepackage{bbm}
\usepackage{tikz-cd}
\usepackage{tikz}

\usepackage[T1]{fontenc}
\graphicspath{/Figures/}

\usepackage{enumitem}
\usepackage{comment}
\usepackage[pdftex,hidelinks,backref=page]{hyperref}
\hypersetup{
    colorlinks,
    citecolor=magenta,
    filecolor=magenta,
    linkcolor=blue,
    urlcolor=black
}
\usepackage{cleveref}

\usepackage{xcolor}
\usepackage[colorinlistoftodos]{todonotes}
\renewcommand{\emptyset}{\varnothing}

\newcommand{\CC}{\mathbb C}

\newcommand{\D}{\mathrm{D}}

\theoremstyle{definition}
\newtheorem{thm}{Theorem}[section]
\newtheorem{cor}[thm]{Corollary}
\newtheorem{lem}[thm]{Lemma}

\newtheorem{prop}[thm]{Proposition}
\newtheorem{defn}[thm]{Definition}

\newtheorem{eg}[thm]{Example}
\newtheorem{rem}[thm]{Remark}

\newtheorem{maintheorem}{Theorem}	\newtheorem{fact}[thm]{Fact}

\numberwithin{equation}{section}

\newcommand{\qsym}[2][]{
{\ifx&#1&%
  {\operatorname{QSym}_{#2}}
\else
  {{}^{#1}\!\operatorname{QSym}_{#2}}
\fi}
} 

\newcommand{\qseq}[2][]{
{\ifx&#1&%
  {\operatorname{QSeq}_{#2}}
\else
  {{}^{#1}\!\operatorname{QSeq}_{#2}}
\fi}
}

\newcommand{\qsymide}[2][]{
{\ifx&#1&%
  {\operatorname{QSym}_{#2}^+}
\else
  {{}^{#1}\!\operatorname{QSym}_{#2}^+}
\fi}
} 
\newcommand{\sym}[1]{\operatorname{Sym}_{#1}} 
\newcommand{\compatible}[2][]{
{\ifx&#1&%
  {\mathcal{C}(#2)}
\else
  {\mathcal{C}^{m}(#2)}
\fi}
} 
\newcommand{\suchthat}{\;|\;}
\newcommand{\im}[1]{\operatorname{Im}(#1)} 

\newcommand{\schub}[1]{\mathfrak{S}_{#1}} 
\date{}

\newcommand{\idem}{\operatorname{id}} 
\newcommand{\slide}[2][]{
{\ifx&#1&%
  {\mathfrak{F}_{#2}}
\else
  {\mathfrak{F}_{#2}^{\underline{#1}}}
\fi}
} 
\newcommand{\tope}[2][]{
{\ifx&#1&%
  {\mathsf{T}_{#2}}
\else
  {\mathsf{T}_{#2}^{\underline{#1}}}
\fi}
} 
\newcommand{\bope}[2][]{
{\ifx&#1&%
  {\mathsf{B}_{#2}}
\else
  {\mathsf{B}_{#2}^{(#1)}}
\fi}
} 
\newcommand{\End}{\operatorname{End}} 
\newcommand{\Tr}[1]{\mathsf{Tr}({#1})} 

\newcommand{\zigzag}[2][]
{
{\ifx&#1&%
  {\mathsf{ZigZag}_{#2}}
\else
  {\mathsf{ZigZag}_{#2}^{#1}}
\fi}
}

\newcommand{\ltfor}[2][] 
{
{\ifx&#1&%
  {\mathsf{LTFor}_{#2}}
\else
  {\mathsf{LTFor}_{#2}^{#1}}
\fi}
}

\newcommand{\rtfor}[2][] 
{
{\ifx&#1&%
  {\mathsf{RTFor}_{>#2}}
\else
  {\mathsf{RTFor}_{>#2}^{#1}}
\fi}
}

\newcommand{\suppfor}[2][] 
{
{\ifx&#1&%
  {\mathsf{Forest}_{#2}}
\else
  {\mathsf{For}_{#2}^{#1}}
\fi}
}

\newcommand{\binfor}[1][]{
{\ifx&#1&%
    \operatorname{\mathsf{BinFor}}
\else
    \operatorname{\mathsf{BinFor}}^{#1}
\fi}
} 

\newcommand{\hqsym}[2][]{
{\ifx&#1&%
  {\operatorname{HQSym}_{#2}}
\else
  {\operatorname{HQSym}_{#2}^{#1}}
\fi}
} 
\newcommand{\fl}[1]{\mathrm{Fl}_{#1}}

\newcommand{\qscoinv}[2][]{
{\ifx&#1&%
  {\operatorname{QSCoinv}_{#2}}
\else
  {{}^{#1}\!\operatorname{QSCoinv}_{#2}}
\fi}
}

\definecolor{ao}{rgb}{0.0, 0.5, 0.0}

\newcommand{\wh}[1]{\widehat{#1}} 

\renewcommand\emph[1]{\textcolor{blue}{\textit{#1}}} 

\newcommand{\fg}{\mathfrak{g}}      
\newcommand{\fgl}{\mathfrak{gl}}    
\newcommand{\fsl}{\mathfrak{sl}}    
\newcommand{\fh}{\mathfrak{h}}      

\newcommand{\fn}{\mathfrak{n}}      
\newcommand{\fnq}{\mathfrak{n}_{\mathbb{Q}}}
\newcommand{\fr}{\mathfrak{r}}                    
\newcommand{\fri}{\mathfrak{r}_{(i)}}             
\newcommand{\wz}{\mathcal{C}}                     
\newcommand{\wzi}{\mathcal{C}_{(i)}}              
\newcommand{\ad}{\operatorname{ad}} 
\newcommand{\Lie}{\operatorname{Lie}}
\newcommand{\GL}{\operatorname{GL}} 
\newcommand{\SL}{\operatorname{SL}}

\newcommand{\Mat}{\operatorname{Mat}}
\newcommand{\sq}{\operatorname{sq}}
\newcommand{\inv}[1]{\operatorname{I}(#1)} 
\newcommand{\mE}[1]{\mathsf{E}_{#1}} 
\newcommand{\wE}[1]{\mathsf{E}_{#1}} 
\newcommand{\topd}{\operatorname{top}}
\newcommand{\ithbasis}[1]{\varepsilon_{#1}} 

\newcommand{\geom}{\operatorname{geom}}

\newcommand{\comb}{\operatorname{comb}}

\title{A nonnegative formula for Schubert structure constants}

\author{Hunter Spink}
\address{Department of Mathematics,
University of Toronto, Toronto, ON M5S 2E4, Canada}
\email{\href{mailto:hunter.spink@utoronto.ca}{hunter.spink@utoronto.ca}}

\author{Vasu Tewari}
\address{Department of Mathematical and Computational Sciences, University of Toronto Mississauga, Mississauga, ON L5L 1C6, Canada}
\email{\href{mailto:vasu.tewari@utoronto.ca}{vasu.tewari@utoronto.ca}}

\thanks{
HS and VT acknowledge the support of the NSERC, respectively [RGPIN-2024-04181] and [RGPIN-2024-05433].}

\begin{document}

\begin{abstract}
We give a combinatorially nonnegative algorithm for Schubert structure constants. Surprisingly this algorithm appears, essentially unmodified, in Kostant's original paper on the subject. Using linear-algebraic techniques we verify that the formula agrees with the formula computed via products of Schubert polynomials and divided differences.
\end{abstract}

\maketitle 

\section{Introduction}
\label{sec:intro}
Let $\GL_n$ be the invertible matrices over $\mathbb{C}$, with subgroups $B,B^-\subset \GL_n$ of invertible upper and lower triangular matrices. 
The \emph{complete flag variety} $\fl{n}\coloneqq \GL_n/B$ is a smooth projective variety parametrizing complete flags of subspaces $0\subsetneq V_1\subsetneq \cdots \subsetneq V_{n-1}\subsetneq \mathbb{C}^n$. 
Write $\ell(w)$ for the number of inversions in a permutation $w\in S_n$.
The \emph{opposite Schubert variety} $X_w\coloneqq \overline{B^{-}wB/B}\subset \fl{n}$ is the closure of the $B^{-}$-orbit of the flag $wB$; it has codimension $\ell(w)$ in $\fl{n}$.
For $u,v,w\in S_n$ with $\ell(u)+\ell(v)+\ell(w)=\binom{n}{2}$ and generic $g_1,g_2,g_3\in \GL_n$ the translates $g_1X_u$, $g_2X_v$ and $g_3X_w$ meet transversally in finitely many points~\cite{Kleiman74}.
The \emph{geometric Schubert structure constant} $c_{uvw}^{\geom}$ is the number of these points:
\begin{align}\label{eq:geometric}
    c_{uvw}^{\geom}=\#\bigl(g_1X_u\cap g_2X_v\cap g_3X_w\bigr).
\end{align}
Writing $[X_w]\in H^{2\ell(w)}(\fl{n})$ for the class of $X_w$ we have $[X_u][X_v]=\sum_{w}c_{uvw}^{\geom}[X_{w_{\circ}w}]$, where $w_{\circ}$ is the longest element of $S_n$.

One way to understand these constants is as follows. The \emph{Schubert polynomial} $\schub{w}$ of Lascoux--Sch\"utzenberger~\cite{LS82} is determined recursively by $\schub{w_{\circ}}=x_1^{n-1}x_2^{n-2}\cdots x_{n-1}$ and the divided difference recursion~\cite[Theorem~3.14(i)]{BGG73}
$$\partial_{i}\schub{w}=\delta_{\ell(ws_i)<\ell(w)}\schub{ws_i}\quad\text{where}\quad \partial_{i}f=\frac{f-s_i\cdot f}{x_i-x_{i+1}}.$$ 
For $w\in S_n$, the composite $\partial_w\coloneqq \partial_{i_1}\cdots \partial_{i_k}$ is independent of the reduced word $s_{i_1}\cdots s_{i_k}$ for $w$ and $\schub{w}=\partial_{w^{-1}w_{\circ}}\schub{w_\circ}$. Define the \emph{combinatorial Schubert structure constant}
\begin{equation}
\label{eq:combinatorial}c_{uvw}^{\comb}=\partial_{w_\circ}(\schub{u}\schub{v}\schub{w}).\end{equation}
Schubert polynomials are stable with respect to inclusions of symmetric groups $S_1\subset S_2\subset \cdots$ and they form a $\mathbb{Z}$-basis for the polynomials $\mathbb{Z}[x_1,x_2,\ldots]$. 
For $u,v,w\in S_n$ it is well known that this constant alternatively arises as the coefficient of $\schub{w_\circ w}$ when expanding $\schub{u}\schub{v}$ back into the Schubert basis, so these numbers are structure constants for Schubert polynomial multiplication.

Borel~\cite{Borel53} gave the presentation $H^\bullet(\fl{n})\cong\mathbb{Z}[x_1,\ldots,x_n]/\sym{n}^+$, polynomials modulo the ideal generated by symmetric polynomials of positive degree, where $x_i=-c_1(\mathcal{F}_i/\mathcal{F}_{i-1})\in H^2(\fl{n})$ are the negative Chern roots associated to the tautological flag of vector bundles $0\subsetneq \mathcal{F}_1\subsetneq \cdots \subsetneq \mathcal{F}_{n-1}\subsetneq \underline{\mathbb{C}}^n$.
In this presentation the class $[X_w]$ is represented by the Schubert polynomial $\schub{w}(x_1,\ldots,x_n)$~\cite{BGG73,LS82}.
Since the integration map $\int_{\fl{n}}\colon H^{n(n-1)}(\fl{n})\to \mathbb{Z}$ is given by $f\mapsto \partial_{w_{\circ}}f$, we have a geometric proof that
\begin{align}
\label{eq:geomcomb}
c_{uvw}^{\geom}=\int_{\fl{n}}\schub{u}\schub{v}\schub{w}=\partial_{w_{\circ}}(\schub{u}\schub{v}\schub{w})=c_{uvw}^{\comb}.
\end{align}

The formula~\eqref{eq:combinatorial} naturally produces a signed combinatorial expression: Schubert polynomials have a beautiful combinatorial expansion, proved by Billey--Jockusch--Stanley~\cite{BJS93} and now usually phrased in terms of pipe dreams~\cite{BergeronBilley93,KnutsonMiller05}.
Yet the divided differences involve subtraction, so the nonnegativity of $c_{uvw}^{\comb}$ from its geometric description as $c_{uvw}^{\geom}$ in \eqref{eq:geomcomb} is not visible in its natural combinatorial interpretation~\eqref{eq:combinatorial}.
We are thus led to the natural question whether $c_{uvw}^{\comb}$ can be described combinatorially, without geometry, and in a way that makes its nonnegativity evident.
In fact, this question falls within the scope of Hilbert's
fifteenth problem, on the ``rigorous foundation of Schubert's enumerative calculus.'' 
We refer the reader to~\cite[Section~2]{BGP26} for pertinent discussion in this context.

We now state the central result with the bare minimum of notation necessary, deferring the precise details to the main body. Recall that an inversion of $w\in S_n$ is a pair $(i,j)$  where $i<j$ and $w(i)>w(j)$.
We let $C(w)$ be the product of $w(i)-w(j)$ over the inversions $i<j$ of $w$.

\begin{maintheorem}[Section~\ref{sec:expansion}]\label{thm:main}

For $u,v,w\in S_n$ with $\ell(u)+\ell(v)+\ell(w)=\binom{n}{2}$ we have for \emph{linear-algebraic reasons}
\[
    c_{uvw}^{\comb}=A_{uvw}\coloneqq \frac{C(u)C(v)C(w)}{C(w_{\circ})}\sum_{\gamma\in\Gamma}q_{\gamma}\,d_{\gamma}^2 ,
\]
where $\Gamma$ is a finite set, the (possibly signed) integers $d_\gamma$ are computed by an explicit combinatorial algorithm, and each $q_\gamma$ is the reciprocal of a product of positive integers, each counting defective triples (Section~\ref{subsec:defects}). $A_{uvw}$ is fully defined in Theorem~\ref{thm:Auvw}.
\end{maintheorem}
For a proof of this identity where geometric methods are allowed, see Corollary~\ref{cor:Aequalsc}. The algorithm for computing the $d_{\gamma}$ is a linear-algebraic computation in the exterior algebra of the space of strictly upper triangular matrices  expressed cleanly in the elementary matrix basis.
It results in a signed sum but fortuitously the computation of $c_{uvw}$ ends up squaring the $d_{\gamma}$, so the final result is manifestly nonnegative.

\subsection{Combinatorial rules and Kostant's forms}
\label{subsec:context}
Finding a combinatorial rule that explains the nonnegativity of the $c_{uvw}^{\comb}$ is a long-standing central open problem in algebraic combinatorics~\cite{Knutson22,Pak24}, \cite[Problem~11]{Stanley00}.
The gold standard for a combinatorial rule is an explicit combinatorial set whose cardinality is $c_{uvw}$. 
The best understood special case is that of Grassmannian permutations $u$ and $v$ with the same descent. Then $\schub{u}$ and $\schub{v}$ are Schur polynomials, and the $c_{uvw}^{\comb}$ are given by the Littlewood--Richardson rule. This rule was given by Littlewood and Richardson in 1934~\cite{LR34} but was only proven rigorously in the 1970s by Sch\"utzenberger~\cite{Schutzenberger77} and by Thomas~\cite{Thomas78}.
In the last three decades, the hunt for such rules has proven to be a very fertile endeavour, both building bridges between various areas of mathematics and opening new lines of research. For a sense of the spread, see~\cite{BelkaleKumar06,BCF99,Buch02,KnutsonTao99,KTW04,PR24signed}. 
We cannot hope to do justice to this vast corpus. For progress on the $c_{uvw}$ themselves, we refer the reader to the nonexhaustive list~\cite{BergeronSottile98,BKPT16,BuchSottileYong05,Coskun09,CoskunVakil09,FominKirillov99,GaoZhu26,Huang23,HuangPylyavskyy22,Knutson01,KnutsonPurbhoo11,KZJ26a,KZJ26b,KZJ26c,Kogan01,KoganKumar02,Lenart10,LenartSottile03,MeszarosPanovaPostnikov14,NadeauSpinkTewari24,PechenikWeigandt24,Purbhoo06,PurbhooSottile09,Sottile96,SpinkTewari25,Vakil06,Wyser13}.

What should count as combinatorial is itself a delicate question.
Knutson \cite[Section~1.4]{Knutson22} writes that ``the name of the game is to give manifestly nonnegative formulae for the (known to be nonnegative) structure constants'', while Stanley \cite[Problem 11]{Stanley00} asks for a combinatorial interpretation of the $c_{uvw}^{\comb}$, ``thereby combinatorially reproving that they are nonnegative''.
Pak and Robichaux ~\cite[Section~2.2]{PR24pos} cast these requests in the language of complexity theory.
In this setting the gold standard above translates to the requirement that $c_{uvw}^{\comb}$ belong to the class $\#\mathsf{P}$, i.e. $c_{uvw}^{\comb}$ be the number of combinatorial objects of some kind, where one can check quickly whether a given object is of that kind, like in the case of Littlewood--Richardson tableaux.
What is known in these terms is that the $c_{uvw}^{\comb}$ are differences of two functions in $\#\mathsf{P}$~\cite{PR24signed,PR25puzzles}, and that their vanishing can be decided in probabilistic polynomial time~\cite{PR25coRP}.
Whether they lie in $\#\mathsf{P}$ is open, and Pak~\cite[Conjecture~10.1]{Pak24} conjectures that they do not.
Hodges and Yin have proved that computing the $c_{uvw}^{\comb}$ is $\#\mathsf{P}$-hard~\cite[Theorems~1.1 and~1.3]{HodgesYin26}.

We answer the question of describing $c_{uvw}^{\comb}$ without geometry and with its nonnegativity evident.
Our formula is manifestly nonnegative in Knutson's sense: it writes $c_{uvw}^{\comb}$ as a sum of squares of integers with positive rational weights.
Every quantity in it is combinatorial in that it is computed by an explicit finite algorithm.
The formula does not settle whether the $c_{uvw}^{\comb}$ lie in $\#\mathsf{P}$.

Much to our amazement the formula is implicit in Kostant's foundational paper~\cite{Kostant63}.
It follows without essential modification from his explicit harmonic representatives for the Schubert classes of every flag variety $G/B$.
These predate the divided difference operators of Bernstein--Gelfand--Gelfand~\cite{BGG73} and Demazure~\cite{Demazure74} by a decade.
It was Kostant who named Schubert varieties~\cite[Section~2]{BGP26}.
Yet Kostant's forms have not yielded a manifestly nonnegative formula for Schubert structure constants.
His student Koch wrote the product of two Schubert classes in terms of them~\cite[Theorem~4.3]{Koch73} but found the result ``sufficiently complicated that general results are difficult to obtain from it''~\cite[Section~4.4]{Koch73}.

Our main mathematical contribution is to further verify that this sum of squares formula agrees with $c_{uvw}^{\comb}$ via purely linear-algebraic methods. 
This accomplishes what one might hope is the purest form of a combinatorial Hodge theory for Schubert calculus -- geometry stripped to its algebraic bones.

\subsection{Outline}
\label{subsec:outline}
We begin in Section~\ref{sec:Kostant} by presenting Kostant's algorithm for computing certain nonnegative rationals $A_{uvw}$. The remainder of the paper is devoted to showing that these  are indeed the Schubert structure constants $c_{uvw}$.
Section~\ref{sec:models} introduces two foundational perspectives on Schubert calculus: the harmonic forms perspective of Kostant \cite{Kostant63} and the divided difference perspective of Bernstein--Gelfand--Gelfand~\cite{BGG73} and Demazure~\cite{Demazure74}.
Section~\ref{sec:sos} records an explicit sum of squares formula for the harmonic representatives of Schubert classes, which is the main ingredient in the proof of Theorem~\ref{thm:main}. 
Sections~\ref{sec:Di}--\ref{sec:expansion} then establish Theorem~\ref{thm:main} without geometry. 
More specifically, Section~\ref{sec:Di} lifts the ordinary divided difference operator $\partial_i$ to an operator $\D_i$ on Kostant's forms.
Section~\ref{sec:Di_polynomials} then shows that, up to exact forms, the $\D_i$ act on polynomials in forms representing $x_1,\ldots,x_n$ as the $\partial_i$ act on polynomials, and we show in Section~\ref{sec:recursion} that they act on Kostant's forms akin to how the $\partial_i$ act on Schubert polynomials.
Section~\ref{sec:expansion} synthesizes the preceding two results to prove Theorem~\ref{thm:main}.

\subsection{AI disclosure}
\label{subsec:ai_disclosure}

 A ChatGPT 6.2 Astra session in the context of combinatorial Hodge theory and positivity brought forth Kostant’s magic representative, from which the claimed expression follows. Given the vast amount of work that has been done in Schubert calculus since Kostant~\cite{Kostant63} and Bernstein--Gelfand--Gelfand~\cite{BGG73}, the authors decided to revisit Kostant’s work and harmonize it with the divided difference formalism, with the overarching goal of eliminating geometry in favor of linear algebra. We used ChatGPT and Claude for extensive literature searches and help pinning down details as they lay in the literature.
We further used Claude for proofreading.

\section{Kostant's algorithm}
\label{sec:Kostant}

Throughout $n$ is a fixed positive integer.
We let $\ithbasis{1},\ldots,\ithbasis{n}$ comprise the standard basis of $\mathbb{R}^n$, and endow this space with the standard inner product $\langle\cdot,\cdot\rangle$ and norm $\|\cdot\|$ for which the $\ithbasis{i}$ are orthonormal. 
We let $S_n$ denote the symmetric group of permutations on $n$ letters. We will write our permutations in one-line notation.
Finally we fix now and forever the lexicographic ordering on pairs $(i,j)$ with $1\leq i<j\leq n$, often suppressing both parentheses and commas for brevity when writing pairs.

In this section we present Kostant's algorithm. 
The subsequent sections shall prove that it works and explain the motivation.

\subsection{The vectors $z_{\gamma,w}$ and their degrees}
\label{subsec:z}

Define the vector space of strictly upper triangular matrices
\[
    \fnq=\bigoplus_{1\le i < j \le n} \mathbb{Q}\mE{ij},
\]
where $\mE{cd}$ is the $n\times n$ elementary matrix which has $1$ in entry $(c,d)$ and $0$ elsewhere. 
Note that these elementary matrices satisfy
\begin{align}\label{eq:commutator_elementary}
    [\mE{ab},\mE{cd}]=\delta_{bc}\mE{ad}-\delta_{da}\mE{cb},
\end{align}
where $\delta_{ij}$ denotes the Kronecker delta equaling $1$ if $i=j$, and $0$ otherwise.

Given a set $S$ of pairs we define $\wE{S}$ to be the element in $\bigwedge \fnq$ given by $\bigwedge_{ij\in S}\mE{ij}$
with the wedge taken in the lexicographic ordering. The $\wE{S}$ form a basis for $\bigwedge \fnq$ and we refer to them as \emph{monomials.}
For $w\in S_n$, we define the \emph{inversion set}
$\inv{w}=\{ij\suchthat i<j\text{ and }w(i)>w(j)\}$.
Recall that the cardinality of $\inv{w}$ gives the \emph{length} $\ell(w)$ of $w$.
The elements that start our algorithm are the monomials $\wE{\inv{w}}$, which we shall refer to as \emph{inversion monomials}. 
Recall that $w_{\circ}$  is the longest element in $S_n$ and is written as $n\cdots 1$ in one-line notation. 
In particular $\inv{w_{\circ}}$ is the set $\{ij\suchthat 1\leq i<j\leq n\}$ of all pairs.
The monomial $\wE{\topd}\coloneqq \wE{\inv{w_{\circ}}}$ thus spans the top degree graded piece $\bigwedge^{\binom{n}{2}}\fnq$.

\begin{eg}\label{eg:running_section_2}
    Let $w=3142\in S_4$. Then $\inv{w}=\{12,\,14,\, 34\}$ and the inversion monomial $\wE{\inv{w}}$ equals $\mE{12}\wedge\mE{14}\wedge \mE{34}$.
\end{eg}

The derivation $\ad_{\mE{ab}}$ for $1\leq a<b\leq n$ preserves $\fnq$.
We extend it to the  derivation 
$\theta_{ab}$ on $\bigwedge \fnq$  by 
$$
    \theta_{ab}(x_1\wedge \cdots \wedge x_k)=\sum_{i=1}^k(x_1\wedge \cdots \wedge [\mE{ab},x_i]\wedge \cdots \wedge x_k).
$$
Note that it takes $\wE{S}$ to a signed sum of other $\wE{S'}$ with $|S|=|S'|$.
The vectors that matter to us are obtained by applying the aforementioned derivations beginning from inversion monomials.

\begin{defn}
    For $w\in S_n$ and a possibly empty sequence of pairs $\gamma=(a_mb_m,\ldots,a_1b_1)$ where $1\le a_i<b_i\le n$ for $1\leq i\leq m$,  define $z_{\gamma,w}\in \bigwedge^{\ell(w)}\fnq$ by
\[
    z_{\gamma,w}\coloneqq \theta_{a_mb_m}\cdots \theta_{a_1b_1}(\wE{\inv{w}}).
\]
\end{defn}

The fact that commutators of elementary matrices are easily tracked using~\eqref{eq:commutator_elementary} should convince the reader that computing $z_{\gamma,w}$ is combinatorial indeed. 
The following proposition makes it precise, and we illustrate it in Example~\ref{eg:running_z}.

\begin{prop}
\label{prop:zgammasizedifference}
For any sequence of pairs $\gamma$ and $w\in S_n$, the vector
$z_{\gamma,w}$
can be computed
explicitly in the monomial basis. 
Each coefficient is an integer that is the difference of the sizes of two combinatorially defined sets.
\end{prop}

\begin{proof}
    If $\wE{S}=x_1\wedge\cdots\wedge x_r$, then~\eqref{eq:commutator_elementary} implies that each summand $x_1\wedge\cdots\wedge[\mE{ab},x_k]\wedge\cdots\wedge x_r$ of $\theta_{ab}\wE{S}$ is either $0$ or a signed wedge of $r$ elementary matrices, hence $0$ or $\pm\wE{S'}$ with $|S'|=|S|$. The resulting coefficients can be tracked by a branching process with signed monomials on the nodes, so the coefficient of a given monomial is the difference of the number of leaves with the monomial appearing positively and negatively.
\end{proof}
\begin{eg}\label{eg:running_z}
    Let $w=3142$ as in  Example~\ref{eg:running_section_2}. For $\gamma$ equaling the empty sequence $\varnothing$, we clearly have $z_{\varnothing,w}=\wE{\inv{w}}$.
    For $\gamma=(23)$ one computes that
    \[
        z_{(23),w}=\theta_{23}(\mE{12}\wedge\mE{14}\wedge \mE{34})=\mE{12}\wedge\mE{14}\wedge \mE{24}-\mE{13}\wedge\mE{14}\wedge \mE{34}.
    \]
    For $\gamma=(23,23)$, the left panel of Figure~\ref{fig:branching} shows the branching process in the proof of Proposition~\ref{prop:zgammasizedifference}. Each edge applies $\theta_{23}$ to one elementary matrix in the monomial: an edge labelled $ab\mapsto cd$ replaces $\mE{ab}$ by $\pm\mE{cd}$, and elementary matrices that commute with $\mE{23}$ give no edge. No reordering is needed here, so the sign changes exactly when~\eqref{eq:commutator_elementary} contributes a minus sign. The middle row is the expansion of $z_{(23),w}$ above.
    
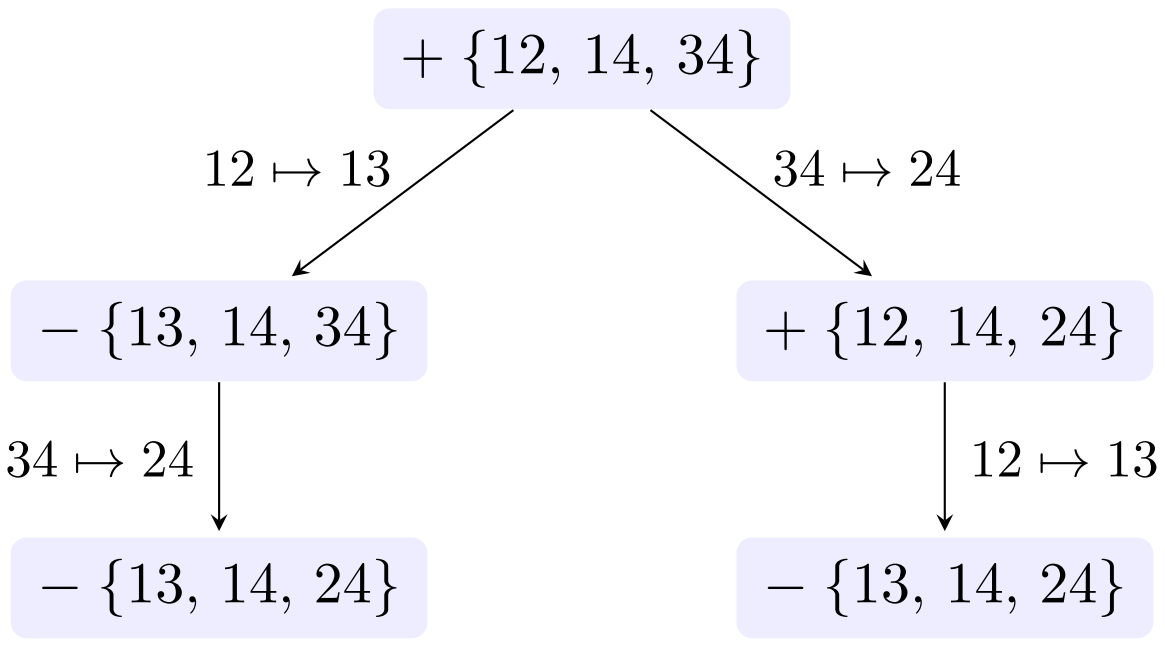
\begin{figure}[ht]
    \centering
    \begin{tikzpicture}[x=1cm,y=1cm,>=stealth,
        box/.style={fill=blue!7, rounded corners=3pt, inner xsep=5pt, inner ysep=4pt},
        lab/.style={font=\small, fill=white, inner sep=1.5pt}]
        \node[box] (r) at (0,0) {$+\ \{12,\,14,\,34\}$};
        \node[box] (a) at (-2.4,-1.8) {$-\ \{13,\,14,\,34\}$};
        \node[box] (b) at (2.4,-1.8) {$+\ \{12,\,14,\,24\}$};
        \node[box] (c) at (-2.4,-3.5) {$-\ \{13,\,14,\,24\}$};
        \node[box] (d) at (2.4,-3.5) {$-\ \{13,\,14,\,24\}$};
        \draw[->, shorten >=1pt] (r) -- node[lab, midway, above left] {$12\mapsto 13$} (a);
        \draw[->, shorten >=1pt] (r) -- node[lab, midway, above right] {$34\mapsto 24$} (b);
        \draw[->, shorten >=1pt] (a) -- node[lab, midway, left=3pt] {$34\mapsto 24$} (c);
        \draw[->, shorten >=1pt] (b) -- node[lab, midway, right=3pt] {$12\mapsto 13$} (d);
        \draw[gray!60] (4.0,0.4) -- (4.0,-3.9);
        \node[anchor=west, align=left] at (4.4,-1.75) {$\begin{aligned}z_{(23,23),w}&=-\mE{13}\wedge\mE{14}\wedge\mE{24}-\mE{13}\wedge\mE{14}\wedge\mE{24}\\&=-2\,\mE{13}\wedge\mE{14}\wedge\mE{24}\end{aligned}$};
    \end{tikzpicture}
    \caption{Left: applying $\theta_{23}$ twice to $\wE{\inv{w}}$ for $w=3142$, one elementary matrix at a time; a node $\pm S$ stands for $\pm\wE{S}$. Right: the signed leaves add up to $z_{(23,23),w}$.}
    \label{fig:branching}
    \end{figure}
\end{eg}

Recall that the top degree component of $\bigwedge \fnq$ is spanned by $\wE{\topd}.$

\begin{defn}
    We define $\deg:\bigwedge^{\binom{n}{2}}\fnq\to \mathbb{Q}$ to be the linear map taking $\wE{\topd}\mapsto 1$.
\end{defn}

We write $\sqcup$ for disjoint union: $A\sqcup B$ denotes $A\cup B$ when $A\cap B=\emptyset$.
\begin{prop}
\label{prop:wedgedegiscomb}
For sequences of pairs $\gamma,\gamma',\gamma''$ and permutations $u,v,w\in S_n$ such that $\ell(u)+\ell(v)+\ell(w)=\binom{n}{2}$, the quantity
    $\deg( z_{\gamma,u}\wedge z_{\gamma',v}\wedge z_{\gamma'',w})$ is an integer that is the difference of the sizes of two combinatorially defined sets.
\end{prop}

\begin{proof}
    For $S,S',S''\subseteq \inv{w_{\circ}}$ with $|S|=\ell(u)$, $|S'|=\ell(v)$ and $|S''|=\ell(w)$ we have
    \[
        \deg( \wE{S}\wedge \wE{S'}\wedge \wE{S''})=\begin{cases}\pm 1&\text{if }S\sqcup S'\sqcup S''=\inv{w_{\circ}},\\0&\text{otherwise,}\end{cases}
    \]
    where the sign is that of the permutation taking $\inv{w_{\circ}}$ in lexicographic order to the concatenation of the lists $S$, $S'$ and $S''$, each in lexicographic order. By Proposition~\ref{prop:zgammasizedifference}, each coefficient of $z_{\gamma,u}$, $z_{\gamma',v}$ and $z_{\gamma'',w}$ in the monomial basis is the difference of the sizes of two combinatorially defined sets. A product of three such differences is again such a difference, so the claim follows by multilinearity of the wedge product.
\end{proof}

\subsection{Defects and admissible sequences}
\label{subsec:defects}

The coefficients that show up in the sum-of-squares formula are products of rationals of the form $\frac{1}{t}$ with $t$ a positive integer determined by $z_{\gamma,w}$, which we shall refer to as ``defect''.

The \emph{positive roots} of the type $A$ root system are the vectors $\ithbasis{i}-\ithbasis{j}$ where $ij\in \inv{w_{\circ}}$.
Given $S\subseteq \inv{w_{\circ}}$ we define the \emph{weight} to be 
\[
    \eta_S=\sum_{ij\in S}(\ithbasis{i}-\ithbasis{j}).
\]
\begin{prop}
\label{prop:etashift}
Let $a<b$. Every monomial $\wE{S'}$ appearing in $\theta_{ab}\wE{S}$ has $\eta_{S'}=\eta_S+\ithbasis{a}-\ithbasis{b}$.
    In particular, if $z\in\bigwedge\fnq$ is a linear combination of monomials $\wE{S}$ all with the same weight $\eta_S=\eta$, then $\theta_{ab}z$ is a linear combination of monomials all with weight $\eta+\ithbasis{a}-\ithbasis{b}$.
\end{prop}

\begin{proof}
By~\eqref{eq:commutator_elementary}, we have that   $[\mE{ab},\mE{bj}]=\mE{aj}$ and $[\mE{ab},\mE{ia}]=-\mE{ib}$, while $\mE{ab}$ commutes with every other $\mE{cd}$ in $\fn_{\mathbb{Q}}$.
Hence each $S'$ is obtained from $S$ by replacing one $bj$ with $aj$ or one $ia$ with $ib$, and either replacement adds $\ithbasis{a}-\ithbasis{b}$ to the weight.
\end{proof}
We let $\rho$ denote the half-sum of all positive roots:
\[
    \rho\coloneqq\frac{1}{2}\eta_{\inv{w_{\circ}}}=
    \frac{1}{2}(n-1,n-3,\ldots,-(n-3),-(n-1)).
\]

Our first definition of defects hides the easy combinatorial definition but serves to highlight how it extends to other Weyl groups of finite type.
\begin{defn}\label{def:defect}
    We define the \emph{defect} of $S\subseteq \inv{w_{\circ}}$ to be $t(S)=\frac{1}{2}(\|\rho\|^2-\|\rho-\eta_S\|^2).$
\end{defn}

Note that the defect  depends only on the weight. What is less obvious is that it is nonnegative.
We motivate the name combinatorially and then establish its basic properties beginning with a more symmetric expression for $t(S)$.
Writing $S^c\coloneqq\inv{w_{\circ}}\setminus S$ and using  $\eta_S+\eta_{S^c}=2\rho$ we get
\begin{equation}\label{eq:defect_symmetric}
    t(S)=\langle\rho,\eta_S\rangle-\frac{1}{2}\langle\eta_S,\eta_S\rangle=\frac{1}{2}\langle\eta_S+\eta_{S^c},\eta_S\rangle-\frac{1}{2}\langle\eta_S,\eta_S\rangle=\frac{1}{2}\langle\eta_S,\eta_{S^c}\rangle.
\end{equation}

\begin{defn}\label{def:defective}
    Given $S\subseteq \inv{w_{\circ}}$, we say that a triple $1\leq i<j<k\leq n$ is \emph{defective} if $S\cap \{ij,jk,ik\}$ is either $\{ij,jk\}$ or $\{ik\}$.    
\end{defn}

\begin{lem}\label{le:defect}
    The quantity $t(S)$ equals the number of defective triples of $S$.
\end{lem}

\begin{proof}
    Roots $\ithbasis{a}-\ithbasis{b}$ and $\ithbasis{c}-\ithbasis{d}$ from $S$ and $S^c$ are perpendicular unless $\{a,b,c,d\}=\{i,j,k\}$ for some $i<j<k$, so~\eqref{eq:defect_symmetric} gives
    $$t(S)=\sum_{i<j<k}\frac{1}{2}\langle \sum_{ab\in S\cap \{ij,ik,jk\}}(\ithbasis{a}-\ithbasis{b}),\sum_{cd\in S^c\cap \{ij,ik,jk\}}(\ithbasis{c}-\ithbasis{d})\rangle.$$
    The only cases where the inner product is not zero are $\frac{1}{2}\langle \ithbasis{i}-\ithbasis{j}+\ithbasis{j}-\ithbasis{k},\ithbasis{i}-\ithbasis{k}\rangle=1$ and $\frac{1}{2}\langle \ithbasis{i}-\ithbasis{k},\ithbasis{i}-\ithbasis{j}+\ithbasis{j}-\ithbasis{k}\rangle=1$, counting defective triples with $S\cap \{ij,jk,ik\}=\{ij,jk\}$ or $\{ik\}$ respectively.
\end{proof}
Note that $S$ has no defective triples if and only if for all $i<j<k$ we have
\[
    ij,jk\in S \implies ik\in S
    \qquad\text{and}\qquad
    ik\in S \implies ij\in S \text{ or } jk\in S .
\]
Identifying $ij$ with the positive root $\ithbasis{i}-\ithbasis{j}$, these conditions say that $S$ and $\inv{w_{\circ}}\setminus S$ are both closed under addition of roots.
It is well known that such sets are precisely the inversion sets $\inv{w}$ for $w\in S_n$ (see for example~\cite[Prop.~5.10]{Kostant61}).

The following is an immediate consequence of Lemma~\ref{le:defect} and the preceding discussion.
\begin{cor}\label{cor:defectnonneg}
    For all sets of pairs $S\subseteq \inv{w_{\circ}}$ we have that $t(S)\ge 0$ with equality exactly when $S=\inv{w}$ for some $w\in S_n$.
\end{cor}

In particular the defect may be thought of as measuring how badly the set $S$ fails to be the set of inversions of a permutation.

By Proposition~\ref{prop:etashift} and Definition~\ref{def:defect}, all monomials of a nonzero $z_{\gamma,u}$ have the same weight, and hence the same defect.
Using Corollary~\ref{cor:defectnonneg} this defect is positive exactly when no monomial of $z_{\gamma,u}$ is an inversion monomial.

\begin{defn}
\label{defn:gamma}
    Say that $\gamma=(a_mb_m,\ldots,a_1b_1)$ is \emph{admissible} with respect to $u$ if $z_{\gamma,u}\ne 0$ and, for each $1\le k\le m$, the defect $t_k$ common to all monomials of $z_{(a_kb_k,\ldots,a_1b_1),u}$ by Proposition~\ref{prop:etashift} satisfies $t_k>0$. For such a $\gamma$ we define
    $$q_{\gamma,u}=\prod_{k=1}^m\frac{1}{t_k}.$$
\end{defn}

We demonstrate the notions of defect and admissibility in the following example.

\begin{eg}\label{eg:running_defect}\label{eg:running_admissible}
We continue Example~\ref{eg:running_z} with $w=3142$.
The corresponding  $\wE{\inv{w}}=\mE{12}\wedge\mE{14}\wedge\mE{34}$ has weight $(2,-1,1,-2)$ and defect $0$.
The two monomials of $z_{(23),w}$ each have weight $(2,0,0,-2)$.
The defective triples of $\{12,14,24\}$ are $134$ and $234$, and those of $\{13,14,34\}$ are $123$ and $124$.
So both monomials have defect $2$.
Definition~\ref{def:defect} gives the same value, since $\|\rho\|^2=5$ and $\|\rho-(2,0,0,-2)\|^2=1$.
The monomial $\mE{13}\wedge\mE{14}\wedge\mE{24}$ of $z_{(23,23),w}$ has weight $(2,1,-1,-2)$ and defective triples $123$ and $234$, so its defect is $2$ as well.

The admissible sequences are exactly the ones computed in Example~\ref{eg:running_z}, i.e. $\varnothing$, $(23)$ and $(23,23)$.
One checks that $\theta_{ab}$ kills $\wE{\inv{w}}$ and $z_{(23),w}$ unless $ab=23$, and additionally it kills $z_{(23,23),w}$ for every $ab$.
So $t_1=t_2=2$, and
\[
q_{\varnothing,w}=1,\qquad q_{(23),w}=\tfrac{1}{2},\qquad q_{(23,23),w}=\tfrac{1}{4}.
\]
\end{eg}

The following crude bound on the length of an admissible $\gamma$ shows that every $u\in S_n$ has only finitely many admissible sequences. 
In particular the algorithm we use to compute $c_{uvw}$ terminates.

\begin{prop}
\label{prop:admissible bound}
   If $\gamma$ is admissible with respect to $u\in S_n$, then the length of $\gamma$ is at most
   \[
       \binom{n+1}{3}-\sum_{ij\in\inv{u}}(j-i).
   \]
\end{prop}

\begin{proof}
    Write $\gamma=(a_mb_m,\ldots,a_1b_1)$, and let $\wE{S}$ be a monomial of $z_{\gamma,u}$, which exists since $z_{\gamma,u}\ne 0$.
    By Proposition~\ref{prop:etashift} we have $\eta_S=\eta_{\inv{u}}+\sum_{k=1}^m(\ithbasis{a_k}-\ithbasis{b_k})$.
    Since $\langle\rho,\ithbasis{i}-\ithbasis{j}\rangle=j-i$ for $i<j$, taking the inner product with $\rho$ gives
    \[
        \sum_{ij\in S}(j-i)=\sum_{ij\in\inv{u}}(j-i)+\sum_{k=1}^m(b_k-a_k)\ge \sum_{ij\in\inv{u}}(j-i)+m.
    \]
    Since $S\subseteq\inv{w_{\circ}}$ and every $j-i$ is positive, the left-hand side is at most $\sum_{1\le i<j\le n}(j-i)=\binom{n+1}{3}$.
    Hence $m\le\binom{n+1}{3}-\sum_{ij\in\inv{u}}(j-i)$.
\end{proof}

\subsection{The sum of squares $A_{uvw}$}
\label{subsec:Auvw}
We now write down the nonnegative formula $A_{uvw}$ that we will show in later sections is equal to $\partial_{w_{\circ}}(\schub{u}\schub{v}\schub{w})$. 
Recall from the introduction the quantity $C(w)=\prod_{ij\in \inv{w}} (w(i)-w(j))$ for $w\in S_n$.
\begin{thm}
\label{thm:Auvw}
    For $u,v,w\in S_n$ with $\ell(u)+\ell(v)+\ell(w)=\binom{n}{2}$, let
    $$A_{uvw}\coloneqq\frac{C(u)C(v)C(w)}{C(w_\circ)}\sum q_{\gamma_u,u}\, q_{\gamma_v,v}\,q_{\gamma_w,w}\deg( z_{\gamma_u,u}\wedge z_{\gamma_v,v}\wedge z_{\gamma_w,w})^2,$$
    where the sum is over all $\gamma_u$, $\gamma_v$ and $\gamma_w$ admissible with respect to $u$, $v$ and $w$ respectively. Then $A_{uvw}$ is an explicit finite $\mathbb{Q}_{\ge 0}$-weighted sum of squares of integers, and each degree in the sum is an integer that is the difference of the sizes of two combinatorially defined sets.
\end{thm}

\begin{proof}
    Proposition~\ref{prop:admissible bound} bounds the lengths of $\gamma_u,\gamma_v,\gamma_w$ by $\binom{n+1}{3}$, thereby ensuring that the sum is finite. 
    By Definition~\ref{defn:gamma} and Lemma~\ref{le:defect}, each weight $q_{\gamma_u,u}\,q_{\gamma_v,v}\,q_{\gamma_w,w}$ is an explicit positive rational number. By Proposition~\ref{prop:wedgedegiscomb}, each degree is the difference of the sizes of two combinatorially defined sets.
\end{proof}

In the notation of Theorem~\ref{thm:main} we have that $\Gamma$ is the set of triples $\gamma=(\gamma_u,\gamma_v,\gamma_w)$ of sequences admissible with respect to $u$, $v$ and $w$, with $q_\gamma=q_{\gamma_u,u}\,q_{\gamma_v,v}\,q_{\gamma_w,w}$ and $d_\gamma=\deg(z_{\gamma_u,u}\wedge z_{\gamma_v,v}\wedge z_{\gamma_w,w})$.
To conclude this section we illustrate the sum-of-squares formula.

\begin{eg}\label{eg:running_A}
Take $n=4$, so that $w_{\circ}=4321$.
Let $u=3142$, $v=1243$ and $w=2314$, so that the lengths add up to $\binom{4}{2}$ indeed.
The prefactor $\frac{C(u)C(v)C(w)}{C(w_\circ)}$ equals $\frac{2}{3}$.
Besides the admissible sequences $\varnothing$, $(23)$ and $(23,23)$ for $u$ from Example~\ref{eg:running_admissible}, one finds the admissible sequences $\varnothing$, $(13)$, $(23)$ and $(12,23)$ for $v$, and $\varnothing$, $(34)$ and $(34,34)$ for $w$.
The sum in Theorem~\ref{thm:Auvw} therefore has $36$ terms.
In fact only two of them are nonzero and we elaborate on that.

By the proof of Proposition~\ref{prop:wedgedegiscomb}, a term is nonzero only if $z_{\gamma_u,u}$, $z_{\gamma_v,v}$ and $z_{\gamma_w,w}$ have monomials $\wE{S_1}$, $\wE{S_2}$ and $\wE{S_3}$ with $S_1\sqcup S_2\sqcup S_3=\inv{w_{\circ}}$.
Then $\eta_{S_1}+\eta_{S_2}+\eta_{S_3}=\eta_{\inv{w_{\circ}}}$, so by Proposition~\ref{prop:etashift} the sum of $\ithbasis{a}-\ithbasis{b}$ over all pairs $ab$ in $\gamma_u$, $\gamma_v$ and $\gamma_w$ is
\[
\eta_{\inv{w_{\circ}}}-\eta_{\inv{u}}-\eta_{\inv{v}}-\eta_{\inv{w}}=(3,1,-1,-3)-(2,-1,1,-2)-(0,0,1,-1)-(1,1,-2,0)=\ithbasis{2}-\ithbasis{3}.
\]
It follows that exactly one of $\gamma_u$, $\gamma_v$, $\gamma_w$ is nonempty, and it must be $(23)$ when so.
Since $\theta_{23}$ kills $\wE{\inv{w}}=\mE{13}\wedge\mE{23}$, it is $\gamma_u$ or $\gamma_v$.
By Examples~\ref{eg:running_z} and~\ref{eg:running_admissible} we have $z_{(23),u}=\mE{12}\wedge\mE{14}\wedge\mE{24}-\mE{13}\wedge\mE{14}\wedge\mE{34}$ and $q_{(23),u}=\frac{1}{2}$, while $z_{(23),v}=\theta_{23}(\mE{34})=\mE{24}$ and $q_{(23),v}=1$.
The two partitions of $\inv{w_{\circ}}$ that arise are as follows.
\[
\begin{array}{|ccc|ccc|c|c|}
\hline
\gamma_u & \gamma_v & \gamma_w & S_1 & S_2 & S_3 & q_{\gamma_u,u}\,q_{\gamma_v,v}\,q_{\gamma_w,w} & \deg(z_{\gamma_u,u}\wedge z_{\gamma_v,v}\wedge z_{\gamma_w,w})\\
\hline
\varnothing & (23) & \varnothing & \{12,14,34\} & \{24\} & \{13,23\} & 1 & 1\\
(23) & \varnothing & \varnothing & \{12,14,24\} & \{34\} & \{13,23\} & \frac{1}{2} & -1\\
\hline
\end{array}
\]
Hence \[
A_{uvw}=\frac{2}{3}\bigl(1\cdot 1^2+\frac{1}{2}\cdot (-1)^2\bigr)=1=c_{uvw}^{\comb}.
\]
\end{eg}

\section{Two models of Schubert calculus}
\label{sec:models}

We begin with some orientation for the reader.
The rest of the paper compares two descriptions of the Schubert class $[X_w]$, and we recall both in this section. 
From this point on all cohomology has complex coefficients, so that Borel's presentation reads
$H^\bullet(\fl{n};\mathbb{C})\cong\mathbb{C}[x_1,\ldots,x_n]/\sym{n}^+.$
Kostant~\cite{Kostant63} gives an invariant differential form on $\fl{n}$ whose class is a positive multiple of $[X_w]$. 
He obtains it from the inversions of $w$ by a finite series of linear operators, and Section~\ref{sec:sos} expands it as a weighted sum of squares of the $z_{\gamma,w}$ of Section~\ref{sec:Kostant}. Bernstein--Gelfand--Gelfand~\cite{BGG73} characterize the same class in Borel's presentation by divided differences. 
Sections~\ref{sec:Di}--\ref{sec:expansion} compare the two descriptions by constructing a divided difference operator on forms.

\subsection{Kostant's harmonic forms}
\label{subsec:kostant}

We begin with the reason linear algebra computes $H^\bullet(\fl{n};\mathbb{C})$. The unitary group $U_n$ acts transitively on $\fl{n}$, and $\fl{n}=U_n/(U_n\cap T)$, where $T=(\mathbb{C}^*)^n$ is the torus of invertible diagonal matrices. Write $\Omega(\fl{n};\mathbb{C})^{U_n}$ for the complex of $U_n$-invariant complex differential forms on $\fl{n}$. Since $U_n$ is compact and connected, a theorem of Chevalley and Eilenberg~\cite[Theorem~2.3]{CE48}, see also~\cite[Lemma~6.9 and (6.9.6)]{Kostant63}, gives
\begin{equation}\label{eq:CE_invariant_forms}
H^\bullet(\fl{n};\mathbb{C})\cong H^\bullet\big(\Omega(\fl{n};\mathbb{C})^{U_n}\big).
\end{equation}
An invariant form is determined by its value at the flag $B$, a form on the tangent space at $B$ that is fixed by $U_n\cap T$. The rest of this subsection makes this complex explicit.

Let $\Mat_{n\times n}=\fn^-\oplus \fh\oplus \fn$ be the decomposition of $n\times n$ matrices into strictly lower triangular, diagonal, and strictly upper triangular matrices. We write $\fr\coloneqq\fn^-\oplus \fn$ for the space of matrices with zero diagonal. We write $\fg=\Lie(\GL_n)=\fgl_n$, and identify $\Mat_{n\times n}$ with both $\fg$ and its dual $\fg^*$ by the trace pairing $(M,N)\mapsto \Tr{MN}$, so that $\bigwedge\fg=\bigwedge\fg^*=C^\bullet(\fg)$. 
We can view $C^\bullet(\fg)$ as a cochain complex with differential $d_{\fg}$ satisfying $d_{\fg}^2=0$ where
$$d_{\fg}\mE{ab}=\sum_{c=1}^n\mE{ac}\wedge \mE{cb}\text{ and }d_{\fg}(\phi\wedge \psi)=d_{\fg}\phi\wedge \psi+(-1)^{p}\phi\wedge d_{\fg}\psi\text{ for }\phi\in\textstyle\bigwedge^p\fg.$$
The torus $T$ acts on $\Mat_{n\times n}$ by conjugation, and $t=\mathrm{diag}(t_1,\ldots,t_n)$ scales $\mE{ab}$ by $t_a/t_b$. 
So the \emph{torus weight} of $\mE{ab}$ is $\ithbasis{a}-\ithbasis{b}$, the torus weight of $\wE{S}$ is  $\eta_S$, and $\wE{S'}^{\top}\otimes \wE{S}$ has weight $\eta_S-\eta_{S'}$, where $\wE{S'}^{\top}$ is the wedge of the transposes of the factors of $\wE{S'}$.

There is a canonical identification of complex $U_n$-invariant differential forms as a torus-weight zero subspace
\begin{equation}\label{eq:invariant_forms_C}
\Omega(\fl{n};\mathbb{C})^{U_n}\cong\left( \bigwedge (\fg/\fh)^*\right)_0\cong (\bigwedge\fr)_0=(\bigwedge \fn^-\otimes \bigwedge \fn)_0\eqqcolon\wz.
\end{equation}
A particularly simple basis for $\wz$ is given by the monomials $\wE{S'}^{\top}\otimes \wE{S}$ with $\eta_{S'}=\eta_S$. There is a canonical expansion of any element in this weight zero subspace as
$$\sum_{\eta_S=\eta_{S'}}a_{S',S}\wE{S'}^\top\otimes \wE{S}\in \wz.$$

The space $\wz$ is in fact the relative cochain complex $C^\bullet(\fg,\fh)$, whose differential is the restriction of the odd derivation on $\bigwedge\fr$ defined by 
$$d\mE{ab}=\sum_{c\ne a,b}\mE{ac}\wedge \mE{cb}\text{ and }d(\phi\wedge \psi)=d\phi\wedge \psi+(-1)^{p}\phi\wedge d\psi\text{ for }\phi\in\textstyle\bigwedge^p\fr$$
to $\wz$ (proof of~\cite[Corollary~5.3.2]{Kostant63}, at (5.3.8)). We note that the fact that $d$ preserves this weight zero subspace is clear from its definition.

\begin{fact}[{~\cite[Proposition~2.9 and proof of Corollary~5.3.2]{Kostant63}}]
When restricted to $\wz$ we have $d=d_{\fg}$. In particular $d^2=0$ on $\wz$.
\end{fact}

\begin{rem}
     In general on the whole of $\bigwedge\fr$ we have $d\ne d_{\fg}$, and $d^2\ne 0$.
\end{rem} 

We say that $\omega\in \wz$ is \emph{closed} if $d\omega=0$ and \emph{exact} if $\omega=d\omega'$ for some $\omega'$. Kostant~\cite[Proposition~6.9]{Kostant63} shows that $d$ corresponds to the exterior derivative under the identification~\eqref{eq:invariant_forms_C}. Together with the isomorphism~\eqref{eq:CE_invariant_forms}, this gives~\cite[(6.9.7)]{Kostant63}
$$H^\bullet(\fl{n};\mathbb{C})\cong\frac{\{\text{closed elements of }\wz\}}{\{\text{exact elements of }\wz\}}.$$

Kostant singles out one closed element in each class using a second operator. 
First we treat $\fr$ as a Lie algebra by keeping the brackets of $\fn^-$ and of $\fn$ and declaring $[\fn^-,\fn]=0$. 
Its boundary map $\partial_{\fr}\colon\bigwedge\fr\to\bigwedge\fr$ is given by 
\begin{align}
\label{eqn:partialfr}\partial_{\fr}(x_1\wedge \cdots \wedge x_m)=\sum_{1\le k< l \le m}(-1)^{k+l+1}[x_k,x_l]\wedge x_1\wedge \cdots \wedge \widehat{x_k}\wedge \cdots \wedge \widehat{x_l}\wedge \cdots \wedge x_m.\end{align}
Thus $\partial_{\fr}$ replaces, up to sign, two factors $\mE{ab}$ and $\mE{bc}$ with $a<b<c$ or $a>b>c$ by $\mE{ac}$. 
The map $\partial_{\fr}$ lowers degree by one, satisfies $\partial_{\fr}^2=0$~\cite[\S2.6]{Kostant63} and preserves $\wz$.

\begin{defn}\label{defn:harmonic}
The \emph{Laplacian} is given by
$$\Delta\coloneqq d\partial_{\fr}+\partial_{\fr}d,$$
and an element $\omega\in\wz$ is \emph{harmonic} if $\Delta\omega=0$.
\end{defn}

\begin{thm}[{\cite[Theorem~4.5, Corollary~5.3.2 and \S3.7]{Kostant63}}]\label{thm:Kostant_harmonic}
An element of $\wz$ is harmonic if and only if it is killed by both $d$ and $\partial_{\fr}$. Every closed element of $\wz$ differs by an exact element from exactly one harmonic element.
\end{thm}

\begin{rem}
Hodge theory represents each class of the smooth projective variety $\fl{n}$ by a form killed by the Laplacian of a Hermitian metric. Kostant's $\Delta$ is in general not of this kind~\cite[Example~3.20]{EvensLu99}. Evens and Lu showed that there is a family of Hermitian metrics $g_t$ with $d_{g_t}^*\to \partial_{\fr}$~\cite[Theorem~5.12]{EvensLu99} on $\mathcal{C}$, and that Kostant's harmonic forms are limits of Hodge harmonic forms for these metrics~\cite[Theorem~5.23]{EvensLu99}. We do not use this.
\end{rem}

A particularly special role will be played in what follows by certain \emph{square elements}.
\begin{defn}
    For $L\in \bigwedge^p\fn$ whose monomials $\wE{S}$ all have the same weight $\eta_S$, we define
$$\sq(L)\coloneqq \textbf{i}^{p^2}L^\dagger\otimes L\in \wz,$$
where $\dagger$ is complex conjugate transpose: $(c\,\mE{a_1b_1}\wedge \cdots \wedge \mE{a_pb_p})^{\dagger}=\overline{c}\,\mE{b_1a_1}\wedge \cdots \wedge \mE{b_pa_p}$. 
\end{defn}

For such $L\in \bigwedge^p\fn$ and $M\in \bigwedge^q\fn$, the normalization by $\textbf{i}^{p^2}$ gives the nice relations
$$\sq(L)\sq(M)=\sq(L\wedge M)=\sq(M\wedge L)=\sq(M)\sq(L).$$
The first equality holds because moving $M^\dagger$ past $L$ contributes the sign $(-1)^{pq}$ and $\textbf{i}^{(p+q)^2}=(-1)^{pq}\,\textbf{i}^{p^2}\textbf{i}^{q^2}$. The others follow because $M\wedge L=\pm L\wedge M$ and squares have even degree.

For $i<j$ the derivation $\theta_{ji}$ of $\bigwedge\fn^-$ extends $\ad_{\mE{ji}}$, in the same way as the derivation $\theta_{ij}$ of $\bigwedge\fn$ in Section~\ref{subsec:z}. 
To find the harmonic elements explicitly, Kostant computes the following.
\begin{thm}[{~\cite[(2.8.1), (2.8.2), (5.6.7) and (5.6.9)]{Kostant63} }] 
\label{thm:KostantLaplacian}
$\Delta=2(\mathcal{L}+\mathcal{E})$ on $\wz$, where
$$\mathcal{E}(\wE{S'}^\top\otimes \wE{S})=\sum_{i<j} \theta_{ji}\wE{S'}^{\top}\otimes\theta_{ij}\wE{S}\quad\text{and}\quad\mathcal{L}(\wE{S'}^{\top}\otimes \wE{S})=t(S)\,\wE{S'}^{\top}\otimes \wE{S}.$$
Here $t(S)$ is the defect of Definition~\ref{def:defect}. 
\end{thm}
Define the partial inverse $\mathcal{G}$ of $\mathcal{L}$ by
$$\mathcal{G}(\wE{S'}^{\top}\otimes \wE{S})=\begin{cases}\frac{1}{t(S)}\wE{S'}^{\top}\otimes \wE{S}&t(S)\ne 0\\
0&\text{otherwise.}\end{cases}$$

\begin{thm}[{\cite[Theorem~5.6]{Kostant63}}]\label{thm:Kostant_formula}
Let $R\coloneqq-\mathcal{G}\mathcal{E}$. The elements
$$s_w\coloneqq\sum_{i\ge 0} R^i\sq(\wE{\inv{w}}),\qquad w\in S_n,$$
form a basis of the space of harmonic elements of $\wz$. The sum is finite: $\mathcal{E}$ strictly increases $\langle\rho,\eta_S\rangle$ in any monomial $\wE{S'}^\top\otimes \wE{S}$ and $\mathcal{G}$ does not change it, so $R$ is nilpotent~\cite[Lemma~4.6]{Kostant63}.
\end{thm}
\begin{rem}
We note that Kostant's proofs of Theorems~\ref{thm:Kostant_harmonic}, ~\ref{thm:KostantLaplacian}, and ~\ref{thm:Kostant_formula} are entirely linear-algebraic. We will freely use them in our subsequent combinatorial proofs. The subsequent geometric results in the remainder of Section~\ref{sec:models} will not be used in our proof of Theorem~\ref{thm:main}.
\end{rem}

Geometrically, the $s_w$ represent the Schubert classes, up to explicit scalars. To state this, we normalize the integral of a form of degree $2p$ over a cycle of complex dimension $p$ by the factor $(2\pi)^{-p}$.

\begin{thm}[{\cite[Theorem~6.15]{Kostant63} and~\cite[Theorem~3.1]{KostantKumar86}}]\label{thm:duality}
For $w\in S_n$ let $\hat{s}_w\coloneqq C(w)s_w$. The forms $\hat{s}_w$ are Kronecker dual to the homology basis of Schubert cycles $X^w\coloneqq \overline{BwB/B}$ under the integration pairing:
$$\int_{X^{w'}}\hat{s}_{w}=\delta_{w,w'}\qquad\text{for }\ell(w)=\ell(w').$$
\end{thm}

Kostant proved that the $s_w$ are dual to this basis up to positive scalars, which he wrote as integrals and evaluated for simple reflections~\cite[Theorem~6.15 and Proposition~6.16]{Kostant63}. Kostant and Kumar evaluated these integrals for every $w$~\cite[Theorem~3.1]{KostantKumar86}; see also~\cite[Theorem~43]{BelkaleKumar06} and~\cite[(33)]{EvensLu99}. In their notation $X^w$ is the closure of the cell $V_{w^{-1}}$, and in the normalization above their formula gives the scalar $1/C(w)$, since the product of the $\langle\rho,\gamma\rangle$ over the positive roots $\gamma$ with $w^{-1}\gamma$ negative is $C(w)$. Equivalently, since the bases $\{[X^w]\suchthat w\in S_n\}$ and $\{[X_w]\suchthat w\in S_n\}$ are dual under the intersection pairing, the de Rham class of $(2\pi)^{-\ell(w)}\hat{s}_w$ is the Poincar\'e dual class of $X_w$.

The top degree of $\wz$ is one-dimensional, spanned by $\sq(\wE{\topd})$, and
\begin{equation}
\label{eqn:integralnorm}\int_{\fl{n}}\sq(\wE{\topd})=\frac{1}{C(w_\circ)}.
\end{equation}
This is the case $w=w_\circ$ of Theorem~\ref{thm:duality}, since $X^{w_\circ}=\fl{n}$ and $s_{w_\circ}=\sq(\wE{\topd})$.
\subsection{Bernstein--Gelfand--Gelfand and divided differences}
\label{subsec:BGG}
Bernstein--Gelfand--Gelfand~\cite{BGG73} found a different perspective on Schubert cycles and their Kronecker duals. This gives the contemporary formulation of Schubert calculus~\cite[Chapter~10]{Fulton97}, \cite{Manivel01} and~\cite[Chapter~10]{AndersonFulton24}: in Borel's presentation, pairing with a Schubert cycle is a divided difference followed by evaluation at zero. For a polynomial $f$ and a cycle $X$ in $\fl{n}$, write $\langle f,X\rangle$ for the value on $X$ of the class of $f$ in Borel's presentation.

\begin{thm}[{\cite[Theorem~4.1]{BGG73}}]\label{thm:BGG}
For every polynomial $f$ and every $w\in S_n$
$$\langle f(x_1,\ldots,x_n),X^w\rangle=(\partial_w f)(0,\ldots,0).$$
\end{thm}

In particular the Schubert polynomial $\schub{w}$ represents the class Kronecker dual to $X^w$, since $(\partial_v\schub{w})(0,\ldots,0)=\delta_{v,w}$ when $\ell(v)=\ell(w)$.

Divided differences also come from a geometric push-pull construction, which we shall lift to forms in  Section~\ref{sec:Di}. 
Let $\pi_i:\fl{n}\to \GL_n/P_i$ be the map forgetting the subspace $V_i$ of a flag, where $P_i$ is the $i$'th minimal parabolic subgroup. Then at the level of cycles we have~\cite[Theorem~5.7]{BGG73}
$$\pi_i^*(\pi_i)_*X^{w}=\begin{cases}X^{ws_i}&w(i)<w(i+1),\\0&w(i)>w(i+1).\end{cases}$$
Under the integration pairing $H^\bullet(\fl{n})\otimes H_\bullet(\fl{n})\to \mathbb{C}$, there is an adjointness
$$\langle f(x_1,\ldots,x_n),(\pi_i^*)(\pi_i)_*X\rangle=\langle (\partial_i f)(x_1,\ldots,x_n),X\rangle.$$
Together with the fact that $\langle f(x_1,\ldots,x_n),X^{\idem}\rangle=f(0,\ldots,0)$, this proves that the Kronecker dual classes to the $X^w$, if expressed in terms of $x_1,\ldots,x_n$, satisfy the divided difference recursion. 
Bernstein--Gelfand--Gelfand chose the representative~\cite[Theorem~3.15]{BGG73} $\frac{1}{n!}\prod_{1\le i<j\le n} (x_i-x_j)$ for the Kronecker dual to $X^{w_{\circ}}$ -- it was later shown by Lascoux--Sch\"utzenberger that the representative $\schub{w_{\circ}}(x_1,\ldots,x_n)=x_1^{n-1}x_2^{n-2}\cdots x_{n-1}$ yields nicer polynomial representatives in type $A$ that are stable with respect to the inclusions $S_1\subset S_2\subset \cdots$, which give the Schubert polynomials~\cite{LS82}.

\section{Kostant's forms as sums of squares}
\label{sec:sos}

We now expand Kostant's harmonic representatives from Theorem~\ref{thm:Kostant_formula} in terms of the vectors $z_{\gamma,w}$ from Section~\ref{sec:Kostant}.
Each $s_w$ is a positive sum of squares $\sq(z_{\gamma,w})$ and multiplying three such expressions yields $A_{uvw}$ up to a normalization constant. Subsequently Theorem~\ref{thm:duality} identifies $A_{uvw}$ with the corresponding Schubert structure constant.

\begin{prop}
\label{prop:RsqL}
Let $L=\sum a_S\wE{S}\in \bigwedge^p \fn$, and suppose that all $S$ with $a_S\ne 0$ have the same weight $\eta_S=\eta$. For $i<j$ let
$$t_{ij}=\tfrac{1}{2}\big(\|\rho\|^2-\|\rho-\eta-\ithbasis{i}+\ithbasis{j}\|^2\big),$$
the common defect of all terms of $\theta_{ij}L$. Then
    $$R\sq(L)=\sum_{i<j,\ t_{ij}\ne 0}\frac{1}{t_{ij}}\sq(\theta_{ij}L).$$
\end{prop}

\begin{proof}
    Because $\theta_{ji}(L^\dagger)=-(\theta_{ij}L)^\dagger$, we have
    $$\mathcal{E}\sq(L)=\sum _{i<j}(\theta_{ji}\otimes \theta_{ij})(\textbf{i}^{p^2}L^{\dagger}\otimes L)=-\sum_{i<j}\textbf{i}^{p^2}(\theta_{ij}L)^{\dagger}\otimes (\theta_{ij}L)=-\sum_{i<j} \sq(\theta_{ij}L).$$
    By Proposition~\ref{prop:etashift}, every term $\wE{S'}$ of $\theta_{ij}L$ has $\eta_{S'}=\eta+\ithbasis{i}-\ithbasis{j}$, hence defect $t(S')=t_{ij}$. So, by the definition of $\mathcal{G}$ in Section~\ref{subsec:kostant}, $\mathcal{G}\sq(\theta_{ij}L)$ is $\frac{1}{t_{ij}}\sq(\theta_{ij}L)$ if $t_{ij}\ne 0$ and $0$ otherwise. Since $R=-\mathcal{G}\mathcal{E}$, the claim follows.
\end{proof}

\begin{thm}\label{thm:swsos}
For $w\in S_n$, we have 
$$s_w=\sum_{\gamma\text{ admissible with respect to }w}q_{\gamma,w}\,\sq(z_{\gamma,w})\in \wz.$$
\end{thm}
\begin{proof}
This follows by Proposition~\ref{prop:RsqL} from the definitions of $s_w$ and $q_{\gamma,w}$. Indeed, iterating Proposition~\ref{prop:RsqL} expands $s_w=\sum_{m\ge0}R^m\sq(\wE{\inv{w}})$ as the sum of $q_{\gamma,w}\sq(z_{\gamma,w})$ over the sequences $\gamma$ with $z_{\gamma,w}\ne0$ whose defects $t_k$ are nonzero. By Corollary~\ref{cor:defectnonneg} these defects are nonnegative and so these $\gamma$ are precisely the admissible ones.
\end{proof}

\begin{eg}\label{eg:s3142}
    Say $w=3142$. From Examples~\ref{eg:running_admissible} and~\ref{eg:running_z} we know that the admissible sequences are $\varnothing$, $(23)$, and $(23,23)$, and the corresponding $q_{\gamma,w}$ are $1$, $\frac{1}{2}$, and $\frac{1}{4}$ respectively.
    Theorem~\ref{thm:swsos} in addition to the fact that $\sq(cL)=|c|^2\sq(L)$ gives:
    \begin{align*}
        s_{3142}&=\sq(\mE{12}\wedge\mE{14}\wedge\mE{34})+\tfrac{1}{2}\sq(\mE{12}\wedge\mE{14}\wedge\mE{24}-\mE{13}\wedge\mE{14}\wedge\mE{34})+\sq(\mE{13}\wedge\mE{14}\wedge\mE{24}).
    \end{align*}
\end{eg}

\begin{cor}
\label{cor:Auvwcombsprod}
    For $u,v,w\in S_n$ with $\ell(u)+\ell(v)+\ell(w)=\binom{n}{2}$,
    there is a combinatorial proof that $C(w_\circ)A_{uvw}$ is the coefficient of $\sq(\wE{\topd})$ in the product $\hat{s}_u\hat{s}_v\hat{s}_w$.
\end{cor}
\begin{proof} 
By Theorem~\ref{thm:swsos} and the relation $\sq(L)\sq(M)=\sq(L\wedge M)$ we have \[
\hat{s}_u\hat{s}_v\hat{s}_w=C(u)C(v)C(w)\sum q_{\gamma_u,u}q_{\gamma_v,v}q_{\gamma_w,w}\sq(z_{\gamma_u,u}\wedge z_{\gamma_v,v}\wedge z_{\gamma_w,w}),\]
where the sum is over all $\gamma_u$, $\gamma_v$ and $\gamma_w$ admissible with respect to $u$, $v$ and $w$ respectively.
The $\sq(\wE{\topd})$-coefficient is then $C(w_\circ)A_{uvw}$ by definition of $\sq$ and $A_{uvw}$.
\end{proof}

\begin{cor}\label{cor:Aequalsc}
    There is a geometric proof that  $A_{uvw}=c_{uvw}^{\geom}=c_{uvw}^{\comb}$.
\end{cor}

\begin{proof}
    As noted in \eqref{eq:geomcomb} there is a geometric proof that $c_{uvw}^{\geom}=c_{uvw}^{\comb}$.
    By Theorem~\ref{thm:duality} and the discussion after it, the structure constant $c_{uvw}^{\geom}$ is computed as  $\int_{\fl{n}} \hat{s}_u\hat{s}_v\hat{s}_w$, which is equal to $A_{uvw}$ by \eqref{eqn:integralnorm} and Corollary~\ref{cor:Auvwcombsprod}.
\end{proof}

We therefore at this point have a combinatorially nonnegative formula for the Schubert structure constants $c_{uvw}^{\geom}=c_{uvw}^{\comb}$, but with a geometric proof via Theorem~\ref{thm:duality}. Sections~\ref{sec:Di}--\ref{sec:expansion} remove this input. 
They prove $A_{uvw}=c_{uvw}^{\comb}$ by linear algebra, replacing integration over Schubert cycles by a divided difference operator on forms.

\section{A divided difference operator on forms}
\label{sec:Di}
We now take our first steps towards combinatorializing all remaining geometry. 
This requires us to first upgrade the operator $\partial_i=\pi_i^*(\pi_{i})_*:H^\bullet(\fl{n})\to H^\bullet(\fl{n})$ to an operator $\D_i$ on closed forms. 
The map $(\pi_i)_*$ corresponds to integration of closed forms along the fibers of the $\mathbb{P}^1$-bundle $\fl{n}\to \GL_n/P_i$, and $(\pi_i)^*$ corresponds to pullback of closed forms. This tells us how $\D_i$ should be defined.

Let $\fri\coloneqq\fn^-_{(i)}\oplus \fn_{(i)}\subset \fr$ be the ideal where the coefficients of $\mE{i,i+1}$ and $\mE{i+1,i}$ are zero, and let \[
\wzi\coloneqq(\bigwedge\fri)_0.\] 
The derivations $\theta_{i,i+1}$ and $\theta_{i+1,i}$ act on $\fn_{(i)}^-$ and on $\fn_{(i)}$, so these spaces are naturally representations of the $\fsl_2$-triple
$$e_i=\theta_{i,i+1}\qquad f_i=\theta_{i+1,i}\qquad h_i=[e_i,f_i]=\theta_{i,i}-\theta_{i+1,i+1},$$
and therefore so is $\bigwedge\fri=\bigwedge \fn_{(i)}^-\otimes \bigwedge \fn_{(i)}$.
Let \[
\Pi_i:\bigwedge \fg\to \bigwedge \fg
\]
be the projection onto the trivial subrepresentation of the $\fsl_2$-triple $(e_i,f_i,h_i)$. It is a polynomial in the Casimir $e_if_i+f_ie_i+\frac{1}{2}h_i^2$ so it restricts to a map $\bigwedge \fri\to \bigwedge \fri$, and it preserves torus weights so restricts further to a map $\wzi\to \wzi$.

The \emph{contraction} $\kappa_{ab}:\bigwedge \fg\to \bigwedge \fg$ is the odd derivation
$$\kappa_{ab}\mE{cd}=\delta_{(a,b)=(c,d)}\text{ and }\kappa_{ab}(\phi\wedge \psi)=\kappa_{ab}\phi\wedge \psi+(-1)^{p}\phi\wedge \kappa_{ab}\psi\text{ for }\phi\in\textstyle\bigwedge^p\fg.$$
In other words, $\kappa_{ab}(\mE{ab}\wedge \psi_1+\psi_2)=\psi_1$ if neither $\psi_1$ nor $\psi_2$ involves $\mE{ab}$.
These restrict to maps on $\bigwedge\fr$ with the same formula.

\begin{defn}
Define the map $\D_i=\Pi_i\Sigma_i:\wz\to \wzi$
    where $$\Sigma_i=\textbf{i}^{-1}\kappa_{i,i+1}\kappa_{i+1,i}:\wz\to \wzi$$
    takes $\sq(\mE{i,i+1})\wedge \psi_1+\psi_2$ to $\psi_1$ (where each term of $\psi_1$ has no $\mE{i,i+1}$ or $\mE{i+1,i}$, and each term of $\psi_2$ has at most one of these). Note that $\Sigma_i$ preserves torus weight as it removes one factor of weight $\ithbasis{i}-\ithbasis{i+1}$ and one of weight $\ithbasis{i+1}-\ithbasis{i}$. 
\end{defn}

Geometrically, $\Pi_i\Sigma_i$ corresponds to $(\pi_i)_*$ via integrating and then averaging over the Levi $\SL_2$ to create an invariant differential form on $\GL_n/P_i$. The implicit inclusion $\wzi\hookrightarrow \wz$ then corresponds to $\pi_i^*$. 

\begin{eg}\label{eg:D1s3142}
Let $n=4$ and $i=1$. One checks from Example~\ref{eg:s3142} that
\[
\Sigma_1 s_{3142}=\sq(\mE{14}\wedge\mE{34})+\tfrac{1}{2}\sq(\mE{14}\wedge\mE{24}).
\]
We apply $\Pi_1$ to each summand separately.
In $\fn_{(1)}$ the elementary matrices $\mE{13},\mE{23}$ and $\mE{14},\mE{24}$ span two copies of the standard representation $\CC^2$ of $\fsl_2$, and $\mE{34}$ spans a trivial one.
Hence $\mE{14}\wedge\mE{24}$ spans a copy of $\bigwedge^2\CC^2$, which is also trivial. Therefore
\[
\Pi_1\sq(\mE{14}\wedge\mE{24})=\sq(\mE{14}\wedge\mE{24}).
\]
It remains to compute $\Pi_1\sq(x)$ for $x=\mE{14}\wedge\mE{34}$. Now $x$ and $y=\mE{24}\wedge\mE{34}$ span another copy $V$ of $\CC^2$ since $\mE{34}$ is invariant. Next note that $x^{\top}$ and $y^{\top}$ are the dual basis to $x$ and $y$ under the trace pairing, which is $\fsl_2$-invariant. So $V^{\top}$ is the dual representation of $V$.

In the basis $\{x,y\}$ of $V$ we see that $\sq(x)=x^{\top}\otimes x$ and $\sq(y)=y^{\top}\otimes y$ become the diagonal matrix units $\operatorname{diag}(1,0)$ and $\operatorname{diag}(0,1)$ of $V^{\top}\otimes V=\End(V)$. By Schur's lemma the invariant matrices are the scalar ones, so
\[
\Pi_1\sq(x)=\Pi_1\Bigl(\tfrac{1}{2}\bigl(\sq(x)+\sq(y)\bigr)+\tfrac{1}{2}\bigl(\sq(x)-\sq(y)\bigr)\Bigr)=\tfrac{1}{2}\bigl(\sq(x)+\sq(y)\bigr).
\]
Altogether we get that
\[
\D_1s_{3142}=\Pi_1\sq(\mE{14}\wedge\mE{34})+\tfrac{1}{2}\Pi_1\sq(\mE{14}\wedge\mE{24})=\tfrac{1}{2}\bigl(\sq(\mE{14}\wedge\mE{34})+\sq(\mE{24}\wedge\mE{34})+\sq(\mE{14}\wedge\mE{24})\bigr).
\]
\end{eg}

To simplify the following exposition, we state some identities due to Cartan~\cite[Expos\'e~19, \S2]{Cartan50} (see also~\cite[(3.9.5)]{Kostant61}), specialized to $e_i$ and $f_i$.

\begin{fact}
\label{fact:Cartan}
The following are true.
\begin{enumerate}
    \item $d_{\fg}$ commutes with $e_i,f_i$.
    \item $\kappa_{i+1,i}d_{\fg}+d_{\fg}\kappa_{i+1,i}=e_i$ and $\kappa_{i,i+1}d_{\fg}+d_{\fg}\kappa_{i,i+1}=f_i$.
    \item  $e_i\kappa_{cd}-\kappa_{cd}e_i=\delta_{i+1,d}\kappa_{c,i}-\delta_{i,c}\kappa_{i+1,d}$ and $f_i\kappa_{cd}-\kappa_{cd}f_i=\delta_{i,d}\kappa_{c,i+1}-\delta_{i+1,c}\kappa_{i,d}$.
\end{enumerate}
\end{fact}

\begin{cor}
\label{cor:closedinpiimage}
    All closed forms in $\wzi$ are in the image of $\Pi_i$.
\end{cor}

\begin{proof}
    By Fact~\ref{fact:Cartan}(2) this follows as the contractions $\kappa_{i+1,i},\kappa_{i,i+1}$ kill $\bigwedge\fri$ and the differential $d_{\fg}=d$ sends closed forms to zero.
\end{proof}
\begin{thm}\label{thm:Dicommutesd}
The map $\D_i$ commutes with $d$ on $\wz$:
    $$\D_id=d\D_i.$$
    In particular $\D_i$ preserves closed forms and exact forms in $\wz$ and so descends to a linear map $\D_i:H^\bullet(\fl{n})\to H^\bullet(\fl{n})$.
\end{thm}

\begin{proof}
We want to show that $\Pi_i\Sigma_id=d\Pi_i\Sigma_i$. We first claim that $\Pi_id_{\fg}=d_{\fg}\Pi_i$. 
This follows because $d_{\fg}$ commutes with $e_i$ and $f_i$ by Fact~\ref{fact:Cartan}(1), and $\Pi_i$ is a polynomial in the Casimir $e_if_i+f_ie_i+\frac{1}{2}h_i^2$. It thus suffices to show that $\Pi_i(\Sigma_id-d\Sigma_i)=0$. Note that $\Pi_ie_i=\Pi_if_i=0$. We compute by Fact~\ref{fact:Cartan}(2,3) in $\bigwedge \fg$ that
\begin{align*}
\Pi_id_{\fg}\kappa_{i,i+1}\kappa_{i+1,i}&=-\Pi_i\kappa_{i,i+1}d_{\fg} \kappa_{i+1,i}\\
&=\Pi_i \kappa_{i,i+1}(\kappa_{i+1,i}d_{\fg}-e_i)\\
&=\Pi_i (\kappa_{i,i+1}\kappa_{i+1,i}d_{\fg}+\kappa_{i,i}-\kappa_{i+1,i+1})
\end{align*}
which agrees with $\Pi_i\kappa_{i,i+1}\kappa_{i+1,i}d_{\fg}$ on $\wz$. We conclude as $d=d_{\fg}$ on $\wz$ and $\Sigma_i=\textbf{i}^{-1}\kappa_{i,i+1}\kappa_{i+1,i}$.
\end{proof}

Taken together with Corollary~\ref{cor:closedinpiimage}, the next result lets us pull closed forms in $\wzi$ out of $\D_i$.

\begin{prop}\label{prop:Dibeta}
If $\beta\in \wzi\cap \im{\Pi_i}$ and $\psi\in \wz$, then
    $\D_i(\beta \wedge \psi)=\beta\wedge \D_i\psi$.
\end{prop}

\begin{proof}
    The form $\beta$ has no $\mE{i,i+1}$ or $\mE{i+1,i}$, so $\Sigma_i(\beta\wedge \psi)=\beta\wedge \Sigma_i \psi$. Since $\beta$ also lies in $\im{\Pi_i}$, we conclude $\D_i(\beta \wedge \psi)=\Pi_i\Sigma_i(\beta\wedge \psi)=\Pi_i(\beta\wedge \Sigma_i\psi)=\beta\wedge \Pi_i\Sigma_i\psi=\beta\wedge \D_i\psi$.
\end{proof}

\section{$\D_i$ on polynomials in the $\omega_j$}
\label{sec:Di_polynomials}
Define the closed $2$-form
$$\omega_j\coloneqq -\textbf{i}d_{\fg}\wE{jj}= \sum_{j<b}\sq(\mE{jb})-\sum_{a<j} \sq(\mE{aj})\in \wz.$$
\begin{rem}
It is straightforward to check from Theorem~\ref{thm:Kostant_harmonic} that $\omega_1+\cdots+\omega_i=\sum_{a\le i < b}\sq(\wE{ab})$ is harmonic. In fact, the later Corollary~\ref{cor:sqcoeffsw}(3) will identify it with $\hat{s}_{s_i}$. Since the corresponding Schubert polynomial is $x_1+\cdots+x_i$, in the BGG model $\omega_j/2\pi$ represents the cohomology class $x_j$.
\end{rem}
Our goal in this section is to show that $\D_i(f(\omega_1,\ldots,\omega_n))$ and $(\partial_if)(\omega_1,\ldots,\omega_n)$ agree up to an exact form.

\begin{prop}\label{prop:omegainimage}
$$\omega_1,\ldots,\wh{\omega_i},\wh{\omega_{i+1}},\ldots,\omega_n,\omega_i+\omega_{i+1}\in \wzi\cap \im{\Pi_i}.$$
\end{prop}

\begin{proof}
The form $\omega_k$ for $k\not\in \{i,i+1\}$ has no $\mE{i,i+1}$ nor $\mE{i+1,i}$ terms, and in $\omega_i+\omega_{i+1}$ the terms involving $\mE{i,i+1}$ or $\mE{i+1,i}$ cancel.
    By Corollary~\ref{cor:closedinpiimage}, because the listed forms are closed and lie in $\bigwedge \fri$, they lie in the image of $\Pi_i$.
\end{proof}
 
\begin{prop}\label{prop:detOmega}
    There exists a $3$-form $\chi_i\in \wz$ and a closed $4$-form $\det \Omega\in \wzi\cap \im{\Pi_i}$ such that
    $$\omega_i\wedge \omega_{i+1}=-\det\Omega-d\chi_i.$$
\end{prop}

\begin{proof}

We are going to define
$$\Omega_{ab}=\sum_{c\ne i,i+1}\mE{ac}\wedge \mE{cb}\text{ for }a,b\in \{i,i+1\}.$$
These are two-forms, so they commute with each other. Explicitly,
$$\begin{bmatrix}\Omega_{ii}&\Omega_{i,i+1}\\\Omega_{i+1,i}&\Omega_{i+1,i+1}\end{bmatrix}=\begin{bmatrix}\textbf{i}\omega_i+\mE{i+1,i}\wedge \mE{i,i+1}&d\mE{i,i+1}\\
d\mE{i+1,i}&\textbf{i}\omega_{i+1}-\mE{i+1,i}\wedge \mE{i,i+1}\end{bmatrix}$$
Then we let $\chi_i=\mE{i,i+1}\wedge \Omega_{i+1,i}$, and $\det\Omega\coloneqq \Omega_{ii}\Omega_{i+1,i+1}-\Omega_{i,i+1}\Omega_{i+1,i}$. Manifestly $\chi_i\in \wz$ is a $3$-form and $\det \Omega\in \wzi$ is a $4$-form.
    We see $$d\chi_i=d\mE{i,i+1}\wedge \Omega_{i+1,i}-\mE{i,i+1}\wedge d\Omega_{i+1,i}=\Omega_{i,i+1}\Omega_{i+1,i}-\mE{i,i+1}\wedge d\Omega_{i+1,i}.$$
    On the other hand,
    $$\omega_i\wedge \omega_{i+1}+\det \Omega=\mE{i,i+1}\wedge \mE{i+1,i}\wedge (\textbf{i}\omega_i-\textbf{i}\omega_{i+1})-\Omega_{i,i+1}\Omega_{i+1,i}.$$
    To show the sum of the expressions in these two lines is zero, it suffices to show that $d\Omega_{i+1,i}=(\textbf{i}\omega_i-\textbf{i}\omega_{i+1})\wedge \mE{i+1,i}$ (we note that the left hand side does not need to vanish even though it equals $d^2\mE{i+1,i}$ because $\mE{i+1,i}\not\in \wz$). We have
    $$d\Omega_{i+1,i}=\sum_{c\ne i,i+1}(d\mE{i+1,c}\wedge \mE{c,i}-\mE{i+1,c}\wedge d\mE{c,i}).$$
    Cancelling the terms $ \mE{i+1,b}\wedge \mE{b,c}\wedge \mE{c,i}-\mE{i+1,b}\wedge \mE{b,c}\wedge \mE{c,i}=0$ with $b\not\in \{i,i+1\}$ we are left with
    $$d\Omega_{i+1,i}=\sum_{c\ne i,i+1}(\mE{i+1,i}\wedge \mE{i,c}\wedge \mE{c,i}-\mE{i+1,c}\wedge \mE{c,i+1}\wedge \mE{i+1,i})=(\textbf{i}\omega_{i}-\textbf{i}\omega_{i+1})\wedge \mE{i+1,i}.$$
    as desired. 

    We now see that $\det\Omega=-\omega_i\wedge \omega_{i+1}-d\chi_i$ so $\det \Omega$ is a closed form. Finally, because $\kappa_{i+1,i}$ and $\kappa_{i,i+1}$ kill $\bigwedge\fri$ and $d=d_{\fg}$ on $\wz$, we get that $\det \Omega$ is killed by both $e_i$ and $f_i$, and hence lies in the image of $\Pi_i$.
\end{proof}

\begin{thm}\label{thm:Didivdiff}    $\D_i(f(\omega_1,\ldots,\omega_n))-(\partial_i f)(\omega_1,\ldots,\omega_n)$ is exact.
\end{thm}

\begin{proof}
We can write $f=g+x_ih$ where $g,h$ are polynomials symmetric in $x_i,x_{i+1}$, and $h=\partial_i f$. Let $\overline{\omega}$ be the list of $\omega_1,\ldots,\omega_n$ excluding $\omega_i,\omega_{i+1}$. By Theorem~\ref{thm:Dicommutesd} $\D_i$ sends exact forms to exact forms, so we can replace $f(\omega_1,\ldots,\omega_n)$ with an exact form. By Proposition~\ref{prop:detOmega} $f(\omega_1,\ldots,\omega_n)$ is equal up to an exact form with $g(\overline{\omega},\omega_i+\omega_{i+1},-\det \Omega)+\omega_i h(\overline{\omega},\omega_i+\omega_{i+1},-\det \Omega)$.
By Proposition~\ref{prop:omegainimage} and Proposition~\ref{prop:detOmega}
all of the terms in this expression other than the $\omega_i$ factor on $h$ lie in $\wzi\cap \im{\Pi_i}$, so by Proposition~\ref{prop:Dibeta} we have
$$\D_i(g(\overline{\omega},\omega_i+\omega_{i+1},-\det \Omega)+\omega_i h(\overline{\omega},\omega_i+\omega_{i+1},-\det \Omega))=h(\overline{\omega},\omega_i+\omega_{i+1},-\det \Omega)\D_i\omega_i.$$
We have $\D_i\omega_i=\Pi_i\Sigma_i\omega_i=\Pi_i(1)=1$ and then $h(\overline{\omega},\omega_i+\omega_{i+1},-\det\Omega)$ is equal up to an exact form with $(\partial_i f)(\overline{\omega},\omega_i+\omega_{i+1},\omega_i\omega_{i+1})$, and we conclude. 
\end{proof}

\section{The divided difference recursion for Kostant's forms}
\label{sec:recursion}
Recall the boundary map $\partial_{\fr}$ of Section~\ref{subsec:kostant}. 
Writing $\bigwedge \fr=\bigwedge \fn^-\otimes \bigwedge \fn$, we can express this boundary map in terms of analogously defined boundary maps on $\bigwedge\fn^-$ and $\bigwedge \fn$ by $$\partial_{\fr}(a\otimes b)=\partial_{\fn^-}a\otimes b+(-1)^{\deg(a)}a\otimes \partial_{\fn}b.$$
In other words $\partial_{\fr}=\partial_{\fn^-}\otimes \idem+\operatorname{sgn}\otimes \partial_{\fn}$ where $\operatorname{sgn}(a)=(-1)^{\deg(a)}$ for homogenous $a$.
In what follows we write $\epsilon_{ab}z\coloneqq \wE{ab}\wedge z$, and $\partial_{\fg}$ for the boundary map on $\bigwedge \fg$ defined analogously to \eqref{eqn:partialfr}.
\begin{prop}\label{prop:Diboundary}
    $\D_i$ commutes with $\Delta,\partial_{\fn^-}\otimes \idem,\operatorname{sgn} \otimes \partial_{\fn},\partial_{\fr}$ on $\wz$.
\end{prop}

\begin{proof}
    We already know $\D_i$ commutes with $d$ there, so all of these follow if we can  show it commutes with $\operatorname{sgn}\otimes \partial_{\fn},\partial_{\fn^-}\otimes \idem$. We show this for $ \partial_{\fn^-}\otimes \idem$, the case of $ \operatorname{sgn} \otimes \partial_{\fn}$ is identical. Neither $\mE{i,i+1}$ nor $\mE{i+1,i}$ is a commutator in the direct sum Lie algebra $\fr$, so the contractions $\kappa_{i,i+1}$ and $\kappa_{i+1,i}$ anticommute with $\partial_{\fn^-}\otimes \idem$, and therefore $\Sigma_i=\textbf{i}^{-1}\kappa_{i,i+1}\kappa_{i+1,i}$ commutes with $\partial_{\fn^-}\otimes \idem$. It suffices to show that $\Pi_i$ commutes with $\partial_{\fn^-}\otimes \idem$ on $\wzi$. Since $\Pi_i$ is a polynomial in the Casimir $e_if_i+f_ie_i+\frac{1}{2}h_i^2$, it suffices to show that $\partial_{\fn^-}\otimes \idem$ commutes with $e_i$ and $f_i$ on $\bigwedge \fri$. On $\bigwedge\fg$ we have the identities $e_i=\partial_{\fg} \epsilon_{i,i+1}+\epsilon_{i,i+1}\partial_{\fg}$ and $f_i=\partial_{\fg} \epsilon_{i+1,i}+\epsilon_{i+1,i}\partial_{\fg}$~\cite[(2.7.1)]{Kostant63}, so $e_i$ and $f_i$ commute with $\partial_{\fg}$ because $\partial_{\fg}^2=0$. Since $\fn^-$ and $\fn_{(i)}^-$ are subalgebras of $\fg$, the boundary $\partial_{\fg}$ restricts to $\partial_{\fn^-}$ on $\bigwedge\fn^-$ and maps $\bigwedge\fn_{(i)}^-$ to itself, and $e_i$ and $f_i$ also map $\bigwedge\fn_{(i)}^-$ to itself. Hence $e_i$ and $f_i$ commute with $\partial_{\fn^-}$ on $\bigwedge\fn_{(i)}^-$, and therefore with $\partial_{\fn^-}\otimes \idem$ on $\bigwedge \fri$, as desired. 
\end{proof}

Recall that $\wz$ has a basis of $\wE{S'}^{\top}\otimes \wE{S}$ where $\eta_{S'}=\eta_S$. We may therefore talk about the $(S',S)$-coefficient. We define the $\sq(\wE{S})$-coefficient to be $\textbf{i}^{-|S|^2}$ times the $(S,S)$-coefficient.

\begin{prop}\label{prop:imboundary}\leavevmode
\begin{enumerate}
    \item If $\gamma\ne \emptyset$ then $z_{\gamma,w}\in \im{\partial_{\fn}}$. In particular $\sq(z_{\gamma,w})\in \bigwedge \fn^-\otimes \im {\partial_{\fn}}$.
    \item The coefficient of $\wE{\inv{u}}$ in any vector of $\im{\partial_{\fn}}$ 
    is zero.
    \item The coefficient of $\sq(\wE{\inv{u}})$ in any vector $z\in \bigwedge \fn^- \otimes \im{\partial_{\fn}}$ is zero.
\end{enumerate}
\end{prop}

\begin{proof}\leavevmode
\begin{enumerate}
    \item Write $z_{\gamma,w}=\theta_{a_mb_m}\cdots \theta_{a_1b_1}\wE{\inv{w}}$ with $m\ge 1$. First, we note that $\partial_{\fn}\wE{\inv{w}}=0$ because if a term of $\partial_{\fn}$ merges $E_{ab}$ and $E_{bc}$ to produce $E_{ac}$, then $E_{ac}$ will be a repeated wedge as $ab,bc\in \inv{w}$ implies $ac\in \inv{w}$. Next, the Cartan identity  $\theta_{ab}=\epsilon_{ab}\partial_{\fn}+\partial_{\fn}\epsilon_{ab}$ ~\cite[(2.7.1)]{Kostant63} implies that $\theta_{ab}$ applied to an element of $\ker(\partial_{\fn})$ lies in the image of $\partial_{\fn}$. Applying this fact successively, we conclude $z_{\gamma,w}$ lies in the image of $\partial_{\fn}$. 
    \item The coefficient of $\wE{\inv{u}}$ of anything in the image of $\partial_{\fn}$ is zero, as a term of $\partial_{\fn}$ merges $E_{ab}$ and $E_{bc}$ to give $E_{ac}$, then the resulting monomial omits both $\wE{ab}$ and $\wE{bc}$ but includes $\wE{ac}$, contradicting that $ac\in \inv{u}$ implies one of $ab,bc$ must lie in $\inv{u}$.
    \item This follows from the previous part as the relevant coefficient is of $\wE{\inv{u}}^{\top}\otimes \wE{\inv{u}}$.\qedhere
\end{enumerate}  
\end{proof}
\begin{cor}\label{cor:sqcoeffsw}\leavevmode
\begin{enumerate}
    \item The coefficient of $\wE{\inv{u}}$ in $z_{\gamma,w}\in \bigwedge \fn$ is zero for $\gamma\ne \emptyset$.
    \item The coefficient of $\sq(\wE{\inv{u}})$ in $\sq(z_{\gamma,w})$ is zero whenever $\gamma\ne \emptyset$.
    \item 
    The coefficient of $\sq(\wE{\inv{u}})$ in $s_w$ is $\delta_{u,w}$.
\end{enumerate}
\end{cor}
\begin{proof}
    The first part follows by combining (1) and (2) of Proposition~\ref{prop:imboundary}. The second part follows from combining (1) and (3) of Proposition~\ref{prop:imboundary}.
    For the third part, note that $s_w-\sq(\wE{\inv{w}})=\sum_{\gamma\ne \emptyset}q_{\gamma,w}\sq(z_{\gamma,w})$, so we conclude by the second part.
\end{proof}
\begin{prop}
\label{prop:LieAlgebra}
    Let $g\ge 1$ and let $V_g$ be the dimension $g$ irreducible $\fsl_2$-representation (with highest weight $g-1$). Let $v_0,\ldots,v_{g-1}$ be a basis for $V_g$ and $v_0^*,\ldots,v_{g-1}^*$ a dual basis for $V_g^*$. Then in $V_g^*\otimes V_g$, the projection onto the trivial subrepresentation takes $v_{g-1}^*\otimes v_{g-1}$ to $\frac{1}{g}\sum v_i^*\otimes v_i$.
\end{prop}
\begin{proof}
    Identifying $V_g^*\otimes V_g\cong \End(V_g)$, Schur's Lemma identifies the trivial subrepresentation with the multiples of the identity, and the projection is $A\mapsto tr(A)/g\idem$. The result follows by coordinatizing $\End(V_g)$ using the provided bases.
\end{proof}
\begin{thm}\label{thm:recursion}
We have the recursion   $$\D_i\hat{s}_{w}=\delta_{w(i)>w(i+1)}\hat{s}_{ws_i}.$$
\end{thm}

\begin{proof}
    Because $C(w)=gC(ws_i)$ when $w(i)>w(i+1)$ we can show instead the equivalent statement that $\D_is_w=\frac{1}{g}s_{ws_i}\delta_{w(i)>w(i+1)}$, where $g=w(i)-w(i+1)$. As $\D_i\Delta=\Delta\D_i$, Theorem~\ref{thm:Kostant_formula} implies $\D_is_w=\sum_{\ell(y)=\ell(w)-1}a_ys_y$ for some $a_y\in \mathbb{Q}$. By Corollary~\ref{cor:sqcoeffsw}(3) we know that $a_y$ is the coefficient of $\sq(\wE{\inv{y}})$ in $\D_is_w$.

    We have $$\D_is_w=\D_i \sq(\wE{\inv{w}})+\sum_{\gamma\ne \emptyset}q_{\gamma,w} \D_i\sq(z_{\gamma,w}).$$
    Because $\sq(z_{\gamma,w})\in (\bigwedge \fn^-\otimes \im{\partial_{\fn}})_0=(\operatorname{sgn} \otimes \partial_{\fn})( \mathcal{C})\subset \mathcal{C}$ and $\D_i$ commutes with $\operatorname{sgn} \otimes \partial_{\fn}$ on $\mathcal{C}$ we have $\D_i\sq(z_{\gamma,w})\in (\bigwedge \fn^-\otimes \im{\partial_{\fn}})_0$ and therefore the coefficient of $\sq(\wE{\inv{y}})$ is zero.

    We are thus left to find the coefficient of $\sq(\wE{\inv{y}})$ in $\D_i\sq(\wE{\inv{w}})$. We compute
    $$\D_i\sq(\wE{\inv{w}})=\Pi_i\Sigma_i\sq(\wE{\inv{w}})=\Pi_i\sq(\kappa_{i,i+1}\wE{\inv{w}}).$$
    If $w(i)<w(i+1)$ then $\wE{\inv{w}}$ does not contain $\wE{i,i+1}$, and hence $\kappa_{i,i+1}\wE{\inv{w}}=0$ so $\D_i\sq(\wE{\inv{w}})=0$.

    Suppose now that $w(i)>w(i+1)$. Then $\kappa_{i,i+1}\wE{\inv{w}}=\pm \wE{s_i\cdot \inv{ws_i}}$ where $s_i\cdot \inv{ws_i}$ is obtained by swapping all $i,i+1$ in elements of $\inv{ws_i}$. Therefore, $a_y$ is the $\sq(\wE{\inv{y}})$-coefficient of $\Pi_i\sq(\wE{s_i\cdot \inv{ws_i}})$.

    Since $i(i+1)\not\in \inv{ws_i}$, for $a<i$ we have $a(i+1)\in \inv{ws_i}$ implies $ai\in \inv{ws_i}$, and for $c>i+1$ we have $ic\in \inv{ws_i}$ implies $(i+1)c\in \inv{ws_i}$. So $\wE{\inv{ws_i}}=\pm\beta\wedge x_1\wedge\cdots\wedge x_{g-1}$, where $\beta$ is the wedge of the $\mE{ab}$ with $ab\in\inv{ws_i}$ and $\{a,b\}\cap\{i,i+1\}=\emptyset$ and of the pairs $\mE{ai}\wedge\mE{a,i+1}$ and $\mE{ic}\wedge\mE{i+1,c}$ that occur, and $x_1,\ldots,x_{g-1}$ are the remaining factors. These are $\mE{ki}$ for $k<i$ and $\mE{i+1,k}$ for $k>i+1$, one for each of the $g-1$ positions $k$ with $w(i+1)<w(k)<w(i)$. The operators $e_i$, $f_i$ and $h_i$ kill $\beta$, and $f_ix_j=0$ and $h_ix_j=-x_j$, while $y_j\coloneqq e_ix_j$ is $-\mE{k,i+1}$, respectively $\mE{ik}$, and $e_iy_j=0$. Hence $f_i\wE{\inv{ws_i}}=0$ and $h_i\wE{\inv{ws_i}}=-(g-1)\wE{\inv{ws_i}}$. Therefore $\wE{\inv{ws_i}}$ is the lowest weight vector in the irreducible $\fsl_2$-subrepresentation $V_g$ 
    with basis $v_0,v_1,\ldots,v_{g-1}$ given by $\wE{\inv{ws_i}},e_i\wE{\inv{ws_i}},\frac{1}{2!}e_i^2\wE{\inv{ws_i}}\ldots, \frac{1}{(g-1)!}e_i^{g-1}\wE{\inv{ws_i}}$. Since $e_i$ is an even derivation,
    \begin{align}\label{eqn:gminus1factorial}\frac{1}{(g-1)!}e_i^{g-1}\wE{\inv{ws_i}}=\pm\beta\wedge y_1\wedge\cdots\wedge y_{g-1}=\pm\wE{s_i\cdot\inv{ws_i}},\end{align}
    because swapping $i$ and $i+1$ fixes $\beta$ up to sign and turns each $x_j$ into $\pm y_j$.

    Let $V_g^{\top}\subset \bigwedge \fn^-$ be the $\fsl_2$-subrepresentation obtained by applying $\sum a_i\wE{S}\mapsto \sum a_i\wE{S}^{\top}$.
    Under the trace pairing, we can identify $V^{\top}\cong V^*$, and so there is a dual basis $v_0^*,\ldots,v_{g-1}^*\in V^{\top}$.
    
    Note that the common torus weight of the vectors $v_j$ is $\eta_{\inv{ws_i}}+j(\ithbasis{i}-\ithbasis{i+1})$, which are different for $j=0,\ldots,g-1$, so $v_j^*$ is a multiple of $v_j^{\top}$. In particular $v_0^*=\wE{\inv{ws_i}}^\top$ and $v_{g-1}^*=\pm \wE{s_i\cdot \inv{ws_i}}$ with the sign as in \eqref{eqn:gminus1factorial}.
    
     Therefore by Proposition~\ref{prop:LieAlgebra}, setting $p=\ell(w)-1$ we have $$\Pi_i(\sq( \wE{s_i\cdot\inv{ws_i}}))=\Pi_i(\textbf{i}^{p^2}v_{g-1}^*\otimes v_{g-1})=\frac{1}{g}\sum \textbf{i}^{p^2}v_j^*\otimes v_j=\frac{1}{g}\left(\sq(\wE{\inv{ws_i}})+\sum_{j=1}^{g-1}\textbf{i}^{p^2}v_j^*\otimes v_j\right).$$
     For $j\ge 1$ the vector $v_j$ is a multiple of $z_{\gamma,ws_i}$ for $\gamma$ the pair $i(i+1)$ repeated $j$ times, so by Corollary~\ref{cor:sqcoeffsw}(1) the coefficient of $\wE{\inv{y}}$ is zero and we conclude the $\sq(\wE{\inv{y}})$-coefficient of $v_j^*\otimes v_j$ is zero for all $y$. This implies that the $\sq(\wE{\inv{y}})$-coordinate is $\frac{1}{g}\delta_{y,ws_i}$ as desired. 
\end{proof}

\begin{eg}\label{eg:recursion3142}
For $w=3142$ and $i=1$, Theorem~\ref{thm:recursion} says that $\D_1\hat{s}_{3142}=\hat{s}_{1342}$, which translates to
\[
\D_1s_{3142}=\tfrac{1}{2}s_{1342}.
\]
Indeed, one checks with Theorem~\ref{thm:swsos} that $s_{1342}=\sq(\mE{14}\wedge\mE{34})+\sq(\mE{24}\wedge\mE{34})+\sq(\mE{14}\wedge\mE{24})$, which is twice the value of $\D_1s_{3142}$ from in Example~\ref{eg:D1s3142}.
\end{eg}

\section{Proof of Theorem~\ref{thm:main}}
\label{sec:expansion}
As noted at the beginning of Section~\ref{sec:Di_polynomials}, $\omega_i/2\pi$ represents $x_i$ in cohomology, so for a homogeneous polynomial $f$ of degree $k$ the form $f(\omega_1,\ldots,\omega_n)$ represents $(2\pi)^kf(x_1,\ldots,x_n)$. This form has the explicit expansion
\begin{align}
\label{eqn:omegaexpansion}
f(\omega_1,\ldots,\omega_n)=\sum_{|S|=k} \left( \prod_{ij\in S}\left(\frac{d}{dx_i}-\frac{d}{dx_j}\right)f\right)\sq(\wE{S})
\end{align}
which follows directly from the definition of $\omega_i$, since the $\sq(\mE{ab})$ commute, square to zero and satisfy $\prod_{ab\in S}\sq(\mE{ab})=\sq(\wE{S})$.

\begin{prop}\label{prop:topcoefficient}
If $f$ is homogeneous of degree $\binom{n}{2}$, then the $\sq(\wE{\topd})$-coefficient of $f(\omega_1,\ldots,\omega_n)$ is $C(w_\circ)\,\partial_{w_\circ}f$.
\end{prop}

\begin{proof}
By \eqref{eqn:omegaexpansion} with $S=\inv{w_\circ}$, the coefficient is $\prod_{1\le i<j\le n}\bigl(\frac{d}{dx_i}-\frac{d}{dx_j}\bigr)f$, a constant since $\deg f=\binom{n}{2}$.
Expanding out the Vandermonde, we see that this is the map 
$$
x_1^{a_1}\cdots x_n^{a_n}\mapsto \begin{cases}C(w_{\circ})(-1)^{\ell(w)}&(a_1,\ldots,a_n)=(w(n)-1,\ldots,w(1)-1)\text{ for some }w\in S_n\\0&\text{otherwise,}\end{cases}
$$
which is $C(w_{\circ})$ times the map that is well known to characterize the full symmetrizer $\partial_{w_\circ}$.
\end{proof}

\begin{thm}
\label{thm:swhatschubuptoexact}
    For every $w\in S_n$, the forms $\hat{s}_w$ and $\schub{w}(\omega_1,\ldots,\omega_n)$ differ by an exact form.
\end{thm}
\begin{proof}
For $w=w_\circ$ both forms equal $C(w_\circ)\sq(\wE{\topd})$: the first since $s_{w_\circ}=\sq(\wE{\topd})$, and the second by Proposition~\ref{prop:topcoefficient}, since $\partial_{w_\circ}\schub{w_\circ}=1$ and the top degree of $\wz$ is spanned by $\sq(\wE{\topd})$. 
By repeatedly applying moves of the form $w\mapsto ws_i$ whenever $w(i)>w(i+1)$, we can reach any permutation starting from $w_{\circ}$. 
On the one hand, for any such move we have $\D_i\hat{s}_w=\hat{s}_{ws_i}$ by Theorem~\ref{thm:recursion}.
On the other hand Theorem~\ref{thm:Didivdiff} implies that  $\D_i\bigl(\schub{w}(\omega_1,\ldots,\omega_n)\bigr)$ differs from $(\partial_i\schub{w})(\omega_1,\ldots,\omega_n)=\schub{ws_i}(\omega_1,\ldots,\omega_n)$ by an exact form. 
Since $\D_i$ preserves exact forms by Theorem~\ref{thm:Dicommutesd}, the claim follows by induction on $\binom{n}{2}-\ell(w)$.
\end{proof}

\begin{prop}\label{prop:topdegree}
    The degree $n(n-1)-1$ part of $\mathcal{C}$ is zero. In particular, every exact form of degree $n(n-1)$ is zero.
\end{prop}
\begin{proof}
Any monomial $\wE{S'}^{\top}\otimes\wE{S}$ of degree $n(n-1)-1$ has one of $S,S'$ equal to $\inv{w_\circ}$ and the other of cardinality $\binom{n}{2}-1$. 
So its weight $\eta_S-\eta_{S'}$ is $\pm(\ithbasis{a}-\ithbasis{b})$ for some $a<b$, which is not zero.
\end{proof}

We can now prove Theorem~\ref{thm:main}.

\begin{proof}[Proof of Theorem~\ref{thm:main}]
For clarity let us abbreviate $(\omega_1,\ldots,\omega_n)$ to $\bm{\omega}$.
By Corollary~\ref{cor:Auvwcombsprod}, we know that $C(w_\circ)A_{uvw}$ is the $\sq(\wE{\topd})$-coefficient of $\hat{s}_u\hat{s}_v\hat{s}_w$.
Furthermore by Theorem~\ref{thm:swhatschubuptoexact}, we have that the differences $\hat{s}_u-\schub{u}(\bm{\omega})$, $\hat{s}_v-\schub{v}(\bm{\omega})$ and $\hat{s}_w-\schub{w}(\bm{\omega})$ are exact. 
A basic telescoping argument gives
\[
    \hat{s}_u\hat{s}_v\hat{s}_w-(\schub{u}\schub{v}\schub{w})(\bm{\omega})=(\hat{s}_u-\schub{u}(\bm{\omega}))\,\hat{s}_v\hat{s}_w+\schub{u}(\bm{\omega})\,(\hat{s}_v-\schub{v}(\bm{\omega}))\,\hat{s}_w+\schub{u}(\bm{\omega})\schub{v}(\bm{\omega})\,(\hat{s}_w-\schub{w}(\bm{\omega})).
\]

In each summand on the right hand side the factor in parentheses is exact and the other factors are closed. Indeed the $\hat{s}_u,\hat{s}_v,\hat{s}_w$ are harmonic and hence closed by Theorem~\ref{thm:Kostant_harmonic}. Additionally, $\schub{u}(\bm{\omega})$ and $\schub{v}(\bm{\omega})$ are polynomials in the closed forms $\omega_j$. 
Since a closed form times an exact form is exact, each summand on the right hand side is exact.
Hence $\hat{s}_u\hat{s}_v\hat{s}_w-(\schub{u}\schub{v}\schub{w})(\bm{\omega})$ is an exact form of degree $n(n-1)$, so it must be zero by Proposition~\ref{prop:topdegree}.

To conclude, note that $C(w_\circ)A_{uvw}$ is the $\sq(\wE{\topd})$-coefficient of $(\schub{u}\schub{v}\schub{w})(\bm{\omega})$, which in turn equals  $C(w_\circ)\,\partial_{w_\circ}(\schub{u}\schub{v}\schub{w})=C(w_\circ)\,c_{uvw}^{\comb}$ by Proposition~\ref{prop:topcoefficient}. Dividing by $C(w_\circ)$ gives $A_{uvw}=c_{uvw}^{\comb}$.
\end{proof}

\begin{rem} We emphasize that the argument uses Kostant's Theorems~\ref{thm:Kostant_harmonic}, \ref{thm:KostantLaplacian} and~\ref{thm:Kostant_formula}, whose proofs are linear-algebraic, together with divided differences. In particular, no integral over $\fl{n}$ or any other Schubert cycle is used, and Theorem~\ref{thm:duality} is not used.
\end{rem}

\bibliographystyle{hplain}
\bibliography{kostant_sos_refs}

\end{document}